\documentclass[reqno]{amsart}
\usepackage{amsmath,amssymb,mathtools,esint}
\usepackage[margin=1in,includeheadfoot]{geometry}
\usepackage{microtype,url,cite,needspace}
\usepackage[hidelinks]{hyperref}
\newtheorem{thm}{Theorem}[section]
\newtheorem{lm}[thm]{Lemma}
\newtheorem{prop}[thm]{Proposition}
\newtheorem{crl}[thm]{Corollary}
\theoremstyle{definition}
\newtheorem{rem}[thm]{Remark}

\allowdisplaybreaks[2]
\begin{document}
\pagestyle{plain}
\raggedbottom
\title{Boundary $C^{1,\alpha}$ regularity of the $p$-Laplace system}
\author{Tianyu Guan\\
 \small{School of Mathematical Sciences, Shanghai Jiao Tong University}\\
 \small{Shanghai, China}\\\\
\small{Lihe Wang}\\
 \small{Department of Mathematics, University of Iowa, Iowa City, IA, USA}\\\\
\small{Chunqin Zhou}\\
 \small{School of Mathematical Sciences, Shanghai Jiao Tong University}\\
 \small{Shanghai, China}}
\date{}
\begin{abstract}
In this paper, we study the boundary regularity of the vectorial $p$-Laplace system
with arbitrary $C^{1,\beta}$ Dirichlet data on $C^{1,\beta}$ domains.
For every $n\geq2$ and $1<p<\infty$, we obtain a local $L^\infty$
bound for $Du$ up to the boundary in terms of its $L^p$ norm and
the $C^{1,\beta}$ norm of the data.
We further establish boundary $C^{1,\alpha}$ regularity for all
$1<p<\infty$ in dimension two and for
$|p-2|<\sqrt{(n+1)/(2n-1)}$ in dimensions $n\geq3$.
If $\sigma$ is a H\"older exponent in the interior gradient estimate,
then the boundary estimate holds for every $0<\alpha\leq\beta$
with $\alpha<\sigma$.
The proof combines a compactness argument with a Liouville theorem
for the half-space.
More generally, for fixed $n,N,p$ and $\beta$, a local boundary
$C^{1,\alpha}$ estimate holds for some $\alpha>0$ if and only if
every solution in a half-space with bounded gradient and affine
boundary values is affine.
\end{abstract}
\maketitle

\section{Introduction}
Let $n\geq2$, $N\geq1$, and $1<p<\infty$. We consider the $p$-system
\begin{equation}\label{problem}
 \left\{
 \begin{aligned}
 \operatorname{div}(|Du|^{p-2}Du)&=0&&\text{in }\Omega\subset\mathbb R^n,\\
 u&=g&&\text{on }\partial\Omega,
 \end{aligned}\right.
 \qquad u:\Omega\longrightarrow\mathbb R^N.
\end{equation}
The boundary condition is understood in the Sobolev trace sense.
System~\eqref{problem} is the Euler--Lagrange system for the $p$-energy
$\int_\Omega |Du|^p/p$. When $p=2$, each component of $u$ is harmonic.
For $p\ne2$, the factor $|Du|^{p-2}$ couples the equations and is
degenerate or singular at $Du=0$.
We assume that the boundary and the Dirichlet data are of class
$C^{1,\beta}$, with $0<\beta<1$.

Interior $C^{1,\alpha}$ regularity goes back to
Uhlenbeck~\cite{Uhlenbeck} for $p>2$ and Acerbi and
Fusco~\cite{AcerbiFusco} for $1<p<2$. Wang's compactness proof
\cite[Lemma~2.1 and Sections~2--4]{Wang} treats both ranges.
After bounding the gradient, he either reduces the bound on a smaller
ball or linearizes the system near a nonzero slope.

Uhlenbeck~\cite[pp.~219--220]{Uhlenbeck}
pointed out the difficulty of extending the interior theory to
nonhomogeneous Dirichlet data. The obstruction already appears on
a flat boundary with affine data.

Indeed, if $G|_{\partial\Omega}=g$ and $v=u-G$, then
\[
 \operatorname{div}\bigl(|Dv+DG|^{p-2}(Dv+DG)\bigr)=0,
 \qquad v=0\text{ on }\partial\Omega.
\]
Even for affine $G$, the shifted operator is in general no longer radial
in $Dv$, so odd reflection need not preserve the equation.

In this paper, we obtain a local gradient bound up to the boundary
for every $1<p<\infty$ with arbitrary $C^{1,\beta}$ Dirichlet data.
We also establish boundary $C^{1,\alpha}$ regularity for the full
range of $p$ in dimension two and for $p$ in an explicit interval
around $2$ in higher dimensions.
In both cases, we derive the $C^{1,\alpha}$ estimate via a Liouville
theorem for solutions in a half-space with bounded gradient and
affine boundary values.

We first recall some known results on boundary gradient bounds.
Under homogeneous Dirichlet or Neumann boundary conditions,
Cianchi and Maz'ya~\cite[Theorems~2.1--2.2 and~2.4--2.5]{CianchiMazya}
proved global gradient bounds for all $1<p<\infty$ on smooth bounded
domains and on arbitrary bounded convex domains. For $n\geq3$ they
bound $\|Du\|_\infty^{p-1}$ by the $L^{n,1}$ Lorentz norm of the
right-hand side, subject to the usual compatibility condition in the
Neumann case. They also note that their argument extends to dimension
two if the right-hand side belongs to $L^q$ for some $q>2$
\cite[Remark~2.7]{CianchiMazya}.

For $p>2$, Foss~\cite[Corollary~2]{Foss} proved boundary Lipschitz
regularity for almost minimizers of a class of $C^3$ integrands with
asymptotic $p$-growth, assuming a $C^{1,\beta}$ boundary and
nonhomogeneous $C^{1,\beta}$ Dirichlet data.
Foss, Passarelli di Napoli, and Verde~\cite[Definition~8 and Corollary~1]{FPV}
extended this result to asymptotically convex integrands for
$1<p<\infty$. Their hypotheses require a locally bounded Hessian.
For $f_\varepsilon(P)=(\varepsilon^2+|P|^2)^{p/2}/p$,
$D^2f_\varepsilon(0)=\varepsilon^{p-2}I$. Thus for $1<p<2$
the bound entering their estimates diverges as $\varepsilon\downarrow0$.

B\"ogelein~\cite[Theorem~2.3 and Proposition~4.1]{Boegelein}
proved lateral boundary gradient estimates for the parabolic
$p$-system on $C^{1,\beta}$ domains for $p\geq2$.
Her hypotheses allow $C^{1,\beta}$ data in space with a
time derivative satisfying a Morrey condition.
For stationary solutions and time-independent data,
her local estimate yields the corresponding elliptic
gradient bound after normalization.

We next turn to the H\"older continuity of the gradient up to the
boundary. For nonhomogeneous Dirichlet data on smooth bounded
domains in $\mathbb R^n$, $n\geq3$, Beir\~ao da Veiga
\cite[Theorem~1.1 and Corollary~1.1]{Beirao}
proved that solutions of \eqref{problem} belong to
$W^{2,q}(\Omega)\subset C^{1,1-n/q}(\overline\Omega)$
if $q>n$, $g\in W^{2-1/q,q}(\partial\Omega)$,
$1<p\leq2$ and $C_2(q)(2-p)<1$.
Here $C_2(q)$ is the constant in the Dirichlet estimate
$\|D^2w\|_{L^q}\leq C_2(q)\|\Delta w\|_{L^q}$
for $w$ with zero trace.

In the scalar case, Lieberman~\cite[Sections~2 and~3]{Lieberman}
obtained boundary $C^{1,\alpha}$ regularity with
$C^{1,\beta}$ Dirichlet data on $C^{1,\beta}$ domains.
He combined an interior gradient estimate with a variant of
Krylov's boundary estimate~\cite{Krylov} to obtain a H\"older
estimate for the gradient up to the boundary in a half-ball.
He then treated the general case by perturbation
(see also \cite[Section~3, p.~303]{Lieberman1992}).

Formally, the normalized equations at $Du\ne0$ read
\begin{equation}\label{intro:normalized}
 \begin{aligned}
 N=1:\quad&
 \sum_{i,j=1}^n\left(\delta_{ij}
 +(p-2)\frac{D_i uD_j u}{|Du|^2}\right)D_{ij}u=0,\\
 N>1:\quad&
 \sum_{\nu=1}^N\sum_{i,j=1}^n
 \left(\delta_{\mu\nu}\delta_{ij}
 +(p-2)\frac{D_i u^\mu D_j u^\nu}{|Du|^2}\right)
 D_{ij}u^\nu=0,\qquad 1\leq\mu\leq N.
 \end{aligned}
\end{equation}
The scalar coefficient matrix has eigenvalues $1$ and $p-1$.
For $p\ne2$ and $N>1$, each equation generally involves second
derivatives of other components. Thus the scalar comparison and oscillation estimates do not apply
to each component separately.

For systems with homogeneous Dirichlet or Neumann data, Hamburger
\cite{Hamburger} proved boundary $C^{1,\alpha}$ regularity on
$C^{1,1}$ domains for every $p>1$. For the Dirichlet problem with
zero trace, Breit, Cianchi, Diening, and Schwarzacher
\cite[Corollary~2.7]{BCDS} obtained global estimates for all $p>1$. In particular, on a bounded $C^{1,\beta}$
domain, solutions $u\in W^{1,p}_0(\Omega;\mathbb R^N)$ of
$-\operatorname{div}(|Du|^{p-2}Du)=-\operatorname{div}F$ satisfy
$|Du|^{p-2}Du\in C^{0,\beta}(\overline\Omega)$ if
$F\in C^{0,\beta}(\overline\Omega;\mathbb R^{N\times n})$ and
$0<\beta<\beta_0$, where $\beta_0$ depends only on the structural
parameters. The zero trace allows them to reflect the solution
after flattening the boundary. For general Dirichlet data, the
tangential derivative of $g$ persists under first-order rescaling.

Our first theorem gives a local boundary
gradient bound in terms of the energy and the Dirichlet data for
every $n\geq2$ and $1<p<\infty$. To the best of our knowledge, this is the first such
estimate for $N\geq2$ that covers the full singular range $1<p<2$ on
$C^{1,\beta}$ domains with arbitrary $C^{1,\beta}$ data.

\Needspace{12\baselineskip}
\begin{thm}[Local boundary gradient bound]\label{gradient-proposition}
Let $n\geq2$, $N\geq1$, $1<p<\infty$, and $0<\beta<1$.
Suppose $\partial\Omega\cap B_2$ is $C^{1,\beta}$ and
$g\in C^{1,\beta}(\Gamma_2;\mathbb R^N)$. Let
$u\in W^{1,p}(\Omega_2;\mathbb R^N)$ be a weak solution of
\[
 \operatorname{div}(|Du|^{p-2}Du)=0\text{ in }\Omega_2,
 \qquad u=g\text{ on }\Gamma_2.
\]
Then
\begin{equation}\label{gradient-energy}
 \|Du\|_{L^\infty(\Omega_1)}
 \leq C\left(\|Du\|_{L^p(\Omega_2)}
             +\|g\|_{C^{1,\beta}(\Gamma_2)}\right).
\end{equation}
If $u$ is bounded, the right-hand side may be replaced by
$C(\|u\|_{L^\infty(\Omega_2)}+\|g\|_{C^{1,\beta}(\Gamma_2)})$.
The constant depends only on $n,N,p,\beta$ and the $C^{1,\beta}$
character of $\Gamma_2$.
\end{thm}
The proof of Theorem~\ref{gradient-proposition} builds on the comparison
arguments in \cite{Foss,FPV,Boegelein}. When the local $L^p$ average
of $Du$ is large relative to the boundary data, dividing the rescaled
solution by this average makes its boundary values small. We can then compare it with a $p$-harmonic map in $B_2^+$
that vanishes on $T_2=B_2\cap\{x_n=0\}$. If the approximating slope is small,
the $L^p$ average of $Du$ decreases on a smaller ball. Otherwise, we
linearize about this slope and use excess decay to control the $L^p$
averages of $Du$ at all smaller scales. The interior gradient estimate then gives \eqref{gradient-energy}.

To study the continuity of $Du$ at a boundary point $z$, we use the rescaling
\[
 u_{z,r}(x)=\frac{u(z+rx)-g(z)}{r}.
\]
This rescaling preserves the tangential derivative $a$ of $g$ at $z$.
In coordinates adapted to the tangent plane, any blow-up limit thus
has trace $ax'$ on $\{x_n=0\}$ and, by Theorem~\ref{gradient-proposition},
a bounded gradient.

\begin{thm}[Affine half-space Liouville theorem]\label{liouville}
Let $n\geq2$, $N\geq1$, and $1<p<\infty$. Assume that
\begin{equation}\label{liouville-range}
 n=2,\qquad\text{or}\qquad
 n\geq3\ \text{ and }\ |p-2|<\sqrt{\frac{n+1}{2n-1}}.
\end{equation}
Let $U:\mathbb R^n_+\to\mathbb R^N$ be a weak solution satisfying
\begin{equation}\label{eq:liouville-hypotheses}
 \begin{gathered}
 \operatorname{div}(|DU|^{p-2}DU)=0\text{ in }\mathbb R^n_+,
 \qquad \|DU\|_{L^\infty(\mathbb R^n_+)}<\infty,\\
 U(x',0)=ax'+c,\qquad
 a\in\mathbb R^{N\times(n-1)},\quad c\in\mathbb R^N,
 \end{gathered}
\end{equation}
where the boundary equality is understood in the trace sense.
Then $U(x)=ax'+bx_n+c$ for some $b\in\mathbb R^N$.
\end{thm}

In the plane, the tangential difference
$w_h(x)=U(x+he_1)-U(x)-ah$ has zero trace.
For $p>2$, we estimate $Dw_h$ by testing the difference of the two
equations and using monotonicity. For $1<p\leq2$, we write the tangential difference of $|DU|^{p-2}DU$
as the divergence of a bounded antisymmetric tensor. In both cases a logarithmic cutoff gives $Dw_h=0$.
Hence $U(x)=ax_1+f(x_2)$, and the equation forces $f'$ to be constant.

For $n\geq3$ and $1<p<3$, we first prove that
$U\in W^{2,2}(B_R^+;\mathbb R^N)$ for every $R>0$.
The normalized system gives
$|\Delta U|\leq |p-2||D^2U|$ almost everywhere.
If, in addition, $|p-2|<\sqrt{(n+1)/(2n-1)}$, we combine this
inequality with a weighted Hessian estimate derived from
Koshelev's inequality~\cite[Lemma~2.5]{Koshelev1995} and use a
logarithmic cutoff to conclude that $D^2U=0$.

\Needspace{17\baselineskip}
We now combine the gradient bound of Theorem~\ref{gradient-proposition}
with the half-space theorem to obtain local $C^{1,\alpha}$ regularity
up to the boundary.

\begin{thm}[Local boundary regularity]\label{main}
Let $n\geq2$, $N\geq1$, $1<p<\infty$, and $0<\beta<1$.
Assume \eqref{liouville-range}. Suppose $\partial\Omega\cap B_2$ is
$C^{1,\beta}$ and $g\in C^{1,\beta}(\Gamma_2;\mathbb R^N)$. Let
$u\in W^{1,p}(\Omega_2;\mathbb R^N)$ be a weak solution of
\[
 \operatorname{div}(|Du|^{p-2}Du)=0\text{ in }\Omega_2,
 \qquad u=g\text{ on }\Gamma_2.
\]
Let $\sigma\in(0,1]$ be any H\"older exponent for which the
interior gradient estimate \eqref{interior-input} holds for $p$-harmonic
maps. For every
\[
 0<\alpha\leq\beta,\qquad \alpha<\sigma,
\]
$u$ is $C^{1,\alpha}$ up to $\Gamma_1$ and
\begin{equation}\label{main-estimate}
 \|Du\|_{L^\infty(\Omega_1)}+[Du]_{C^\alpha(\Omega_1)}
 \leq C\left(\|Du\|_{L^p(\Omega_2)}
             +\|g\|_{C^{1,\beta}(\Gamma_2)}\right).
\end{equation}
If $u$ is bounded, the right-hand side may be replaced by
$C(\|u\|_{L^\infty(\Omega_2)}+\|g\|_{C^{1,\beta}(\Gamma_2)})$.
The constant depends only on $n,N,p,\beta,\alpha,\sigma$, the constant
$C_\sigma$ in \eqref{interior-input} and the $C^{1,\beta}$ character
of $\Gamma_2$.
\end{thm}

In particular, if $\beta<\sigma$, then $Du$ has the full H\"older
exponent $\beta$ of the boundary normal and the tangential derivative of $g$.

The proof of Theorem~\ref{main} draws on Wang's compactness arguments
for degenerate elliptic equations and systems~\cite{WangScalar,Wang}
and on Caffarelli's method of successive affine approximation
\cite{Caffarelli1989}. In the degenerate case, Wang uses a weak Harnack
inequality to reduce the interior gradient bound on a smaller ball.
At the boundary, the Dirichlet data determine only the tangential
slope $a$. Even zero boundary values allow a nonzero normal slope.

After normalizing the gradient bound to one, we use compactness and
Theorem~\ref{liouville} to approximate $Du$ in mean square by a
constant matrix $Q=(a\mid b)$ near the boundary point. The radius
of approximation depends on the prescribed accuracy. The key step
in Lemma~\ref{reg:small-slope} is to reduce the gradient bound to
$\rho^\alpha$ at a fixed radius $\rho$, independent of the radius
of approximation, whenever both $|Q|$ and the approximation error
are sufficiently small.

In the contradiction argument for Lemma~\ref{reg:small-slope}, let
$h_j$ be the comparison map for $u_j$ in $B_1^+$. The main difficulty
is to show that $D_n h_j(0)\to0$. If a subsequence of these derivatives
converged to a nonzero vector, the nondegenerate excess decay estimate
would give a positive lower bound for the mean square of $Du_j$ at all
sufficiently small scales, contradicting the smallness of the slope
and the approximation error.

After $k$ reductions, the normalized tangential slope is
$\rho^{-k\alpha}a$. Thus, if $a\ne0$, the iteration reaches the
nondegenerate case in finitely many steps. Linearization then gives
decay of order $\beta$ for the gradient excess.
If the reductions continue indefinitely, the gradient decays to
zero at rate $r^\alpha$.

\Needspace{16\baselineskip}
On a bounded domain, the solution of \eqref{problem} is the unique
minimizer of the $p$-energy with trace $g$. Projection onto the closed
ball centered at the origin with radius $\|g\|_{L^\infty(\partial\Omega)}$
preserves the trace and cannot increase the energy. Hence
$\|u\|_{L^\infty(\Omega)}\leq\|g\|_{L^\infty(\partial\Omega)}$.
The estimate for bounded solutions in Theorem~\ref{main}, the interior
estimates and a finite covering of $\overline\Omega$ give the following
corollary.

\begin{crl}[Global $C^{1,\alpha}$ regularity]\label{intro:boundary-regularity}
Let $\Omega\subset\mathbb R^n$ be a bounded domain with $C^{1,\beta}$
boundary, $0<\beta<1$, and let
$g\in C^{1,\beta}(\partial\Omega;\mathbb R^N)$, $N\geq1$.
Suppose $u\in W^{1,p}(\Omega;\mathbb R^N)$ is a weak solution of
\eqref{problem}. If $1<p<\infty$ and \eqref{liouville-range} holds,
then $u\in C^{1,\alpha}(\overline\Omega;\mathbb R^N)$ with $\alpha$
as in Theorem~\ref{main}, and
\[
 \|u\|_{C^{1,\alpha}(\overline\Omega)}
 \leq C\|g\|_{C^{1,\beta}(\partial\Omega)},
 \qquad C=C(n,N,p,\beta,\alpha,\sigma,C_\sigma,\Omega).
\]
In particular, the estimate holds for
\begin{equation}\label{intro:uniform-interval}
 2-\frac1{\sqrt2}\leq p\leq2+\frac1{\sqrt2}
\end{equation}
in every dimension $n\geq2$.
\end{crl}

\Needspace{12\baselineskip}
In the proof of Theorem~\ref{main}, the restriction on $p$ in higher
dimensions enters only through the half-space Liouville theorem.
\begin{rem}[Boundary regularity and half-space rigidity]\label{higher-dimensional}
Fix $n\geq2$, $N\geq1$, $1<p<\infty$, and $0<\beta<1$.
The local boundary estimate \eqref{main-estimate} holds for some
$\alpha=\alpha(n,N,p,\beta)\in(0,\beta)$ on $C^{1,\beta}$ domains
with arbitrary $C^{1,\beta}$ Dirichlet data if and only if the
following half-space rigidity property holds. For every
$a\in\mathbb R^{N\times(n-1)}$ and $c\in\mathbb R^N$,
\begin{equation}\label{rigidity-n}
 \left.
 \begin{gathered}
  \operatorname{div}(|DU|^{p-2}DU)=0
     \quad\text{weakly in }\mathbb R^n_+,\\
  \|DU\|_{L^\infty(\mathbb R^n_+)}<\infty,
  \qquad U(x',0)=ax'+c
 \end{gathered}
 \right\}
 \quad\Longrightarrow\quad
 U(x)=ax'+bx_n+c
\end{equation}
for some $b\in\mathbb R^N$.
\end{rem}
For $n\geq3$ and $N\geq2$, it remains to determine whether
\eqref{rigidity-n} holds for every $p>1$.

After the preliminaries in Section~\ref{setup}, we prove the two
approximation lemmas in Section~\ref{sec:compactness} and the gradient
bound in Section~\ref{sec:gradient}. Section~\ref{sec:liouville}
establishes the half-space theorem. Section~\ref{reg:section}
derives Theorem~\ref{main} from \eqref{rigidity-n}.

\section{Preliminaries}\label{setup}
\subsection{Notation, weak formulation and algebraic inequalities}
We use the Frobenius inner product $P:Q$ and norm $|P|=(P:P)^{1/2}$.
We write
\begin{equation}\label{notation}
 \begin{gathered}
 \Omega_r(z)=\Omega\cap B_r(z),\quad
 \Gamma_r(z)=\partial\Omega\cap B_r(z),\quad
 (f)_E=\fint_E f=|E|^{-1}\int_E f,\\
 x=(x',x_n),\quad x'=(x_1,\ldots,x_{n-1}),\quad
 \mathbb R^n_+=\{x_n>0\},\quad
 B_r^+=B_r\cap\mathbb R^n_+,\quad T_r=B_r\cap\{x_n=0\},\\
 Q=(a\mid b),\qquad a\in\mathbb R^{N\times(n-1)},\quad
 b\in\mathbb R^N,\qquad Qx=ax'+bx_n.
 \end{gathered}
\end{equation}
We omit the center in $\Omega_r(z)$ and $\Gamma_r(z)$ when $z=0$.
For a domain $\Omega_j$ we use $\Omega_{j,r}$ and $\Gamma_{j,r}$.
The constants $c,C>0$ may change from line to line and depend only on
the indicated parameters. We write $X\asymp Y$ if $cY\le X\le CY$.

The local Dirichlet problem in $\Omega_R(z)$ is
\begin{equation}\label{local-problem}
 \operatorname{div}(|Du|^{p-2}Du)=0\quad\text{in }\Omega_R(z),\qquad
 u=g\quad\text{on }\Gamma_R(z).
\end{equation}
For $u\in W^{1,p}(\Omega_R(z);\mathbb R^N)$ and a Sobolev extension
$G$ of $g$ to $B_R(z)$, this means
\[
 \begin{aligned}
 \zeta(u-G)&\in W^{1,p}_0(\Omega_R(z);\mathbb R^N)
             &&(\zeta\in C_c^\infty(B_R(z))),\\
 \int_{\Omega_R(z)}|Du|^{p-2}Du:D\varphi\,dx&=0
             &&(\varphi\in W^{1,p}_0(\Omega_R(z);\mathbb R^N)).
 \end{aligned}
\]
We write
\begin{equation}\label{en:shifted-energy}
 \begin{gathered}
 \Phi_Q(t)=(|Q|+t)^{p-2}t^2\quad(Q\ne0,\ t\geq0),\qquad
 e_Q^u(r)^2=\fint_{\Omega_r}\Phi_Q(|Du-Q|)\,dx,\\
 E_z(r)=\left(\fint_{\Omega_r(z)}|Du|^p\,dx\right)^{1/p},
 \qquad E(r)=E_0(r).
 \end{gathered}
\end{equation}
Here $e_Q^u(r)$ denotes the excess relative to $Q$ and $E_z(r)$
is the $L^p$ average of $Du$ over $\Omega_r(z)$.

We adopt from Breit et al.~\cite[Section~2.1, p.~153]{BCDKS}
the function $\varphi_{p,a}$, which they used to derive decay
estimates for the mean oscillation of $|Du|^{p-2}Du$.
Here we take $a=|Q|$ and write $\Phi_Q$ for $\varphi_{p,|Q|}$.
In particular, $\Phi_0(t)=t^p$.
For $Q\ne0$, $\Phi_Q$ has quadratic growth near zero and
$p$-growth at infinity.
The function $\Phi_Q$ is convex and, for $s,t\geq0$ and
$\varepsilon>0$,
\begin{equation}\label{en:shifted-properties}
 \begin{gathered}
 \Phi_Q(t)\asymp
 \begin{cases}t^2,&t\le1,\\t^p,&t>1\end{cases}
 \qquad(0<a_0\le|Q|\le a_1),\\
 \Phi_Q(st)\le\max\{s^2,s^p\}\Phi_Q(t),\qquad
 \Phi_Q(t+s)\le C_p(\Phi_Q(t)+\Phi_Q(s)),\\
 \Phi_Q'(t)s\le\varepsilon\Phi_Q(t)+C_{p,\varepsilon}\Phi_Q(s).
 \end{gathered}
\end{equation}
Only the first line requires bounds on $|Q|$. The last follows by splitting
at $s=\varepsilon t/\max\{2,p\}$ and using $t\Phi'_Q(t)\le\max\{2,p\}\Phi_Q(t)$.
For $P,Z\in\mathbb R^{N\times n}$, \cite[(2.5), (2.7)]{BCDKS} gives
\begin{equation}\label{en:shifted-monotonicity}
 \begin{aligned}
 \bigl(|P|^{p-2}P-|Z|^{p-2}Z\bigr):(P-Z)
 &\asymp\bigl||P|^{(p-2)/2}P-|Z|^{(p-2)/2}Z\bigr|^2\\
 &\asymp (|P|+|Z|)^{p-2}|P-Z|^2\asymp\Phi_Z(|P-Z|),\\
 \bigl||P|^{p-2}P-|Z|^{p-2}Z\bigr|&\asymp\Phi_Z'(|P-Z|).
 \end{aligned}
\end{equation}
All products at zero are defined by continuity. If $|Q|/2\le |Z|\le2|Q|$,
then $\Phi_Z(t)\asymp\Phi_Q(t)$ and $\Phi'_Z(t)\asymp\Phi'_Q(t)$.

\subsection{Boundary geometry and Dirichlet data}\label{pre:boundary-geometry}
By a $C^{1,\beta}$ boundary in $B_2$ we mean that there exists
$r_*\in(0,1]$ such that, for every $z\in\Gamma_2$ and
$0<s\leq r_*$ with $B_s(z)\subset B_2$, $\Omega_s(z)$ is the part
of $B_s(z)$ above the graph of a $C^{1,\beta}$ function $\varphi$
on the disk of radius $s$ centered at $z$ in the tangent plane at $z$.
The $C^{1,\beta}$ norms of these functions are uniformly bounded.
Let $n_z$ denote the inward unit normal to $\Gamma_2$ at $z$.
Choose $K_\Omega\geq0$ so that $[D\varphi]_{C^\beta}\le K_\Omega$
on each such disk. Since $D\varphi$ vanishes at the center of the disk,
Taylor's formula gives,
\begin{equation}\label{pre:boundary-flatness}
 \begin{aligned}
 B_s(z)\cap\{(x-z)\cdot n_z>K_\Omega s^{1+\beta}\}
 &\subset\Omega_s(z)\subset
 B_s(z)\cap\{(x-z)\cdot n_z>-K_\Omega s^{1+\beta}\}.
 \end{aligned}
\end{equation}
Let $z_0\in\Gamma_2$ and $t>0$ satisfy
$B_{4t}(z_0)\subset B_2$ and $4t\leq r_*$.
We translate $z_0$ to the origin, rotate $n_{z_0}$ to $e_n$
and rescale by $t$.
The new flatness constant is $t^\beta K_\Omega$. We retain the notation
$\Omega,K_\Omega$ in these coordinates.
For $0<R\le2$ with $K_\Omega R^\beta\le1$, $z,w\in\Gamma_R$,
and $0<s\le r\le R$, we have
\begin{equation}\label{geometry}
 \begin{gathered}
 \min\{|\Omega_r(z)|,|B_r(z)\setminus\Omega|\}\geq cr^n,\qquad
 \frac{|\Omega_r(z)|}{|\Omega_s(z)|}\leq C_v(r/s)^n,\\
 |n_z-n_w|\leq CK_\Omega|z-w|^\beta,\qquad
 |(w-z)\cdot n_z|\leq CK_\Omega|z-w|^{1+\beta}.
 \end{gathered}
\end{equation}
The last two estimates in \eqref{geometry} hold for every $0<R\le2$,
without the restriction $K_\Omega R^\beta\le1$. Indeed, $z$ and $w$
lie on the same graph in $B_4$, so these estimates follow from the
formula for the unit normal and Taylor's formula for the graph function.

For $g\in C^{1,\beta}(\Gamma_R;\mathbb R^N)$, extend its tangential
differential to $\mathbb R^n$ by setting $D_\Gamma g(z)n_z=0$.
We use the seminorm
\[
 [g]_{C^{1,\beta}(\Gamma_R)}
 =[D_\Gamma g]_{C^\beta(\Gamma_R)}
 +\sup_{\substack{z,w\in\Gamma_R\\z\ne w}}
 \frac{|g(w)-g(z)-D_\Gamma g(z)(w-z)|}{|w-z|^{1+\beta}}.
\]
The full norm also includes $\|g\|_\infty+\|D_\Gamma g\|_\infty$.
For the restriction of $ax'$ to $\Gamma_R$, \eqref{geometry} gives
\[
 D_\Gamma(ax')(z)=(a\mid0)(I-n_z\otimes n_z),\qquad
 [ax']_{C^{1,\beta}(\Gamma_R)}\le C|a|K_\Omega .
\]
For $\Omega^{(\ell)}=\ell^{-1}\Omega$ and $g_\ell(y)=g(\ell y)/\ell$,
$0<\ell\le1$, the scaling laws are
\begin{equation}\label{pre:geometry-scaling}
 K_{\Omega^{(\ell)}}=\ell^\beta K_\Omega,\qquad
 [g_\ell]_{C^{1,\beta}(\partial\Omega^{(\ell)}\cap B_R)}
 =\ell^\beta[g]_{C^{1,\beta}(\Gamma_{\ell R})}.
\end{equation}
Applying the Whitney extension theorem~\cite{Whitney} componentwise
in its quantitative form~\cite[Corollary~1.8]{AzagraMudarra}, we obtain
$G\in C^{1,\beta}(B_R;\mathbb R^N)$ such that
\begin{equation}\label{extensions}
 G|_{\Gamma_R}=g,\qquad DG|_{\Gamma_R}=D_\Gamma g,\qquad
 [DG]_{C^\beta(B_R)}\leq C_W[g]_{C^{1,\beta}(\Gamma_R)}.
\end{equation}
In normalized coordinates for \eqref{local-problem} we subtract
$g(0)$ from $u$ and $g$, so that
\[
 0\in\partial\Omega,\qquad n_0=e_n,\qquad g(0)=0,\qquad
 D_\Gamma g(0)=(a\mid0).
\]
We say that a matrix $Q\in\mathbb R^{N\times n}$ is
\emph{compatible} with $g$ at the origin if
\[
 Q=D_\Gamma g(0)+b\otimes e_n=(a\mid b)
 \qquad\text{for some }b\in\mathbb R^N.
\]

\subsection{Interior gradient estimates}\label{pre:interior-section}
We consider exponents $\sigma\in(0,1]$ for which every
$p$-harmonic map $u\in W^{1,p}(B_R;\mathbb R^N)$ satisfies
\begin{equation}\label{interior-input}
 \|Du\|_{L^\infty(B_{R/2})}+R^\sigma[Du]_{C^\sigma(B_{R/2})}
 \le C_\sigma\left(\fint_{B_R}|Du|^p\,dx\right)^{1/p}
\end{equation}
with $C_\sigma$ independent of $u$ and $R$. When $\sigma=1$ we use
the Lipschitz seminorm in \eqref{interior-input} and \eqref{interior-estimate}.

There is at least one such exponent $\sigma_0>0$ with
$\sigma_0,C_{\sigma_0}$ depending only on $n,N,p$. Indeed, by \cite[Theorem~2.6, (2.14)]{BCDKS}, for any
ball $D\Subset B_R$ and $0<\theta\le1/2$,
\[
 \operatorname*{osc}_{\theta D}\bigl(|Du|^{(p-2)/2}Du\bigr)
 \le C\theta^\delta\left(\fint_D|Du|^p\,dx\right)^{1/2}
 \qquad (0<\delta=\delta(n,N,p)<1).
\]
Taking $D=B_{R/4}(x)$, $x\in B_{R/2}$, and comparing with the mean on
$\frac12D$ gives, for $M=(\fint_{B_R}|Du|^p)^{1/p}$,
\[
 \big\||Du|^{(p-2)/2}Du\big\|_{L^\infty(B_{R/2})}
 +R^\delta\big[|Du|^{(p-2)/2}Du\big]_{C^\delta(B_{R/2})}\le CM^{p/2}.
\]
Thus \eqref{en:shifted-monotonicity} yields
\[
 \|Du\|_{L^\infty(B_{R/2})}\le CM,\qquad
 |Du(x)-Du(y)|\le CM
 \begin{cases}
 (|x-y|/R)^{2\delta/p},&p\ge2,\\
 (|x-y|/R)^\delta,&1<p<2
 \end{cases}
 \quad(x,y\in B_{R/2}).
\]
This proves \eqref{interior-input} for $\sigma_0=\delta\min\{1,2/p\}$.

To combine the interior and boundary estimates in Section~\ref{reg:section},
we need an estimate for $Du-P$ uniform in the constant matrix $P$.
Since $u-Px$ need not be $p$-harmonic, we cannot apply
\eqref{interior-input} to it directly.

\begin{prop}[Interior gradient estimate relative to a constant matrix]\label{pre:interior}
Let $u\in W^{1,p}(B_R;\mathbb R^N)$ be $p$-harmonic and let $\sigma$
be any H\"older exponent for which the interior gradient estimate
\eqref{interior-input} holds. For every $P\in\mathbb R^{N\times n}$,
\begin{equation}\label{interior-estimate}
 \|Du-P\|_{L^\infty(B_{R/2})}+R^\sigma[Du]_{C^\sigma(B_{R/2})}
 \le C\fint_{B_R}|Du-P|\,dx,
\end{equation}
where $C=C(n,N,p,\sigma,C_\sigma)$ is independent of $P$.
\end{prop}
\begin{proof}
For $D=B_r(x_0)\Subset B_R$, set $S_D=\|Du-P\|_{L^\infty(D)}$.
We first prove
\[
 \operatorname*{osc}_{\theta D}Du\le C\theta^\sigma S_D
 \qquad (0<\theta\le1/2).
\]
If $|P|\le2S_D$, then \eqref{interior-input} gives
\[
 \operatorname*{osc}_{\theta D}Du
 \le C\theta^\sigma\left(\fint_D |Du|^p\right)^{1/p}
 \le 3C\theta^\sigma S_D .
\]

Suppose $|P|>2S_D$. Put $v(y)=u(x_0+ry)/(r|P|)$ and $P_0=P/|P|$.
By \eqref{interior-input} on balls of radius $1/4$,
\[
 \|Dv-P_0\|_{L^\infty(B_1)}\le S_D/|P|<1/2,\qquad
 [Dv]_{C^\sigma(B_{3/4})}\le C.
\]
For $i=1,\ldots,n$ and $0<|h|<1/4$, set
\[
 \begin{aligned}
 w_h(y)&=\frac{v(y+he_i)-v(y)}{h}-P_0e_i
 =\int_0^1\bigl(Dv(y+the_i)-P_0\bigr)e_i\,dt,\\
 G_t(y)&=(1-t)Dv(y)+tDv(y+he_i),\qquad 0\le t\le1 .
 \end{aligned}
\]
The difference of the equations at $y+he_i$ and $y$, divided by $h$, gives
\[
 \operatorname{div}\!\int_0^1\!
 \left(|G_t|^{p-2}Dw_h+(p-2)|G_t|^{p-4}(G_t:Dw_h)G_t\right)dt=0
 \quad\text{in }B_{1/2}.
\]
Since $|G_t-P_0|\le1/2$ and $[G_t]_{C^{\sigma/2}(B_{1/2})}\le C$, the
ellipticity and H\"older bounds are uniform in $t,h$ and $P$. The interior estimate for linear systems
\cite[Theorem~1.1]{LiNirenberg} gives
\[
 \|Dw_h\|_{L^\infty(B_{1/4})}\le C\|w_h\|_{L^2(B_{1/2})}
 \le C S_D/|P| .
\]
Letting $h\to0$ and scaling back gives
$\operatorname*{osc}_{\theta D}Du\le C\theta S_D$ for $0<\theta\le1/4$.
For $1/4<\theta\le1/2$ use $2S_D$.

To pass to averages, set
\[
 d(x)=7R/8-|x|,\qquad M=\sup_{x\in B_{7R/8}}d(x)^n|Du(x)-P| .
\]
For $D=B_{d(x)/2}(x)$ we have $S_D\le 2^n d(x)^{-n}M$. Hence
\[
 \begin{aligned}
 d(x)^n|Du(x)-P|
 &\le d(x)^n\left(\operatorname*{osc}_{\theta D}Du+
                   \fint_{\theta D}|Du-P|\right)\\
 &\le C\theta^\sigma M+C\theta^{-n}\int_{B_R}|Du-P| .
 \end{aligned}
\]
Taking the supremum and fixing $\theta$ with $C\theta^\sigma\le1/2$ yields
\[
 S_{B_{3R/4}}\le (8/R)^n M\le C\fint_{B_R}|Du-P|.
\]
For $x,y\in B_{R/2}$ with $0<|x-y|<R/8$, use the oscillation bound
on $B_{R/4}(x)$ with $\theta=4|x-y|/R$ and use continuity on the closed subball. For the remaining pairs
use $2S_{B_{3R/4}}$.
\end{proof}

If $h\in W^{1,p}(B_R^+;\mathbb R^N)$ is $p$-harmonic with zero trace
on $T_R$, its odd extension $\widehat h$ is $p$-harmonic in $B_R$.
Indeed, use $\varphi(x',x_n)-\varphi(x',-x_n)$ as a test function
in $B_R^+$ for each $\varphi\in C_c^\infty(B_R;\mathbb R^N)$.
Thus \eqref{interior-input} applies to $\widehat h$ and
$D\widehat h(0)=(0\mid b)$.

\section{Comparison in a half-ball and affine excess decay}\label{sec:compactness}
Fix $n\geq2$, $N\geq1$, and $1<p<\infty$. Throughout this section
we write $m=\max\{2,p\}$.
In Approximation Lemma~A we compare the solution with a $p$-harmonic map
in $B_2^+$ that vanishes on $T_2$, assuming that the boundary is nearly
flat and the Lipschitz seminorm of the boundary data is small.
When $Du$ is close to a nonzero compatible slope $Q=(a\mid b)$,
Approximation Lemma~B compares $u-Qx$ with a solution of the
linearized system. We combine the Taylor expansion of the comparison map
at the origin with the following Caccioppoli inequality to reduce the
excess by changing only $b$.

\begin{lm}[Boundary Caccioppoli inequality]\label{en:boundary-caccioppoli}
Let $u$ solve \eqref{local-problem} in $\Omega_2$ with $u=g$ on $\Gamma_2$,
where $g\in C^{0,1}(\Gamma_2;\mathbb R^N)$ and $g(0)=0$.
Then for any $P\in\mathbb R^{N\times n}$,
\begin{equation}\label{en:affine-caccioppoli}
 \fint_{\Omega_1}\Phi_P(|Du-P|)\,dx
 \le C\fint_{\Omega_2}\Phi_P(|u-Px|)\,dx
     +C\Phi_P\bigl([g-Px]_{\operatorname{Lip}(\Gamma_2)}\bigr),
\end{equation}
where $C$ depends only on $n,N,p$ and $|\Omega_2|/|\Omega_1|$.
\end{lm}

\begin{proof}
Extend $g-Px$ to a Lipschitz map $R$ on $B_2$ such that
\[
 \|R\|_{L^\infty(B_2)}+\|DR\|_{L^\infty(B_2)}
 \le C[g-Px]_{\operatorname{Lip}(\Gamma_2)}.
\]
Take $0\le\eta\le1$ in $C_c^\infty(B_2)$ with $\eta=1$ on $B_1$
and $|D\eta|\le2$. Testing with $\eta^m(u-Px-R)$ gives
\[
 \int_{\Omega_2}\bigl(|Du|^{p-2}Du-|P|^{p-2}P\bigr):
 D\bigl(\eta^m(u-Px-R)\bigr)\,dx=0.
\]
Since $\eta^m\Phi_P(t/\eta)\le\Phi_P(t)$ for $\eta>0$,
\eqref{en:shifted-properties} and \eqref{en:shifted-monotonicity} yield
\begin{align*}
 &\int_{\Omega_2}\eta^m\Phi_P(|Du-P|)\,dx\\
 &\quad\le C\int_{\Omega_2}\Phi_P'(|Du-P|)
       \bigl(\eta^m|DR|+\eta^{m-1}|u-Px-R|\bigr)\,dx\\
 &\quad\le\tfrac12\int_{\Omega_2}\eta^m\Phi_P(|Du-P|)\,dx
       +C\int_{\Omega_2}\bigl(\Phi_P(|DR|)+\Phi_P(|u-Px-R|)\bigr)\,dx .
\end{align*}
Absorbing the first term on the right and dividing by $|\Omega_1|$
gives \eqref{en:affine-caccioppoli}.
\end{proof}

Taking $P=0$ in \eqref{en:affine-caccioppoli} and subtracting $g(0)$
from $u$ gives the boundary estimate below. In the interior we test
with $\eta^m(u-c)$.

\begin{crl}[Caccioppoli inequality]\label{en:caccioppoli}
Let $u$ solve \eqref{local-problem} in $\Omega_2$ with
$g\in C^{0,1}(\Gamma_2;\mathbb R^N)$. Then
\[
 \left(\fint_{\Omega_1}|Du|^p\,dx\right)^{1/p}
 \le C\left(\fint_{\Omega_2}|u-g(0)|^p\,dx\right)^{1/p}
       +C[g]_{\operatorname{Lip}(\Gamma_2)} .
\]
If $u$ solves the $p$-system in $B_2$, then for any $c\in\mathbb R^N$,
\[
 \left(\fint_{B_1}|Du|^p\,dx\right)^{1/p}
 \le C\left(\fint_{B_2}|u-c|^p\,dx\right)^{1/p}.
\]
\end{crl}

\subsection{Comparison in a half-ball}
We use the Minty--Browder argument~\cite{Zeidler} as in the proof of
\cite[Lemma~3.4]{ByunWangZhou} to show that the limit is $p$-harmonic
in $B_2^+$. The same argument gives convergence of the local
$p$-energies and hence strong convergence of the gradients.

\begin{lm}[Approximation Lemma A]\label{en:flat-comparison}
For any $\tau>0$, there exists $0<\delta=\delta(n,N,p,\tau)<1$
such that if $v$ solves \eqref{local-problem} in $\Omega_2$ with $v=g$ on $\Gamma_2$ and
\begin{equation}\label{en:compact-hyp}
 \begin{gathered}
 \fint_{\Omega_2}|Dv|^p\,dx\leq1,\qquad
 [g]_{\operatorname{Lip}(\Gamma_2)}\leq\delta,\\
 B_2\cap\{x_n>\delta\}\subset\Omega_2
 \subset B_2\cap\{x_n>-\delta\},
 \end{gathered}
\end{equation}
then there is $h\in W^{1,p}(B_2^+;\mathbb R^N)$ satisfying
\[
 \operatorname{div}(|Dh|^{p-2}Dh)=0\ \text{in }B_2^+,\qquad
 h|_{T_2}=0,\qquad \fint_{B_2^+}|Dh|^p\,dx\leq1.
\]
Its odd extension $\widehat h$ satisfies
\begin{equation}\label{en:flat-estimate}
 \left(\fint_{\Omega_1}|Dv-D\widehat h|^p\,dx\right)^{1/p}\leq\tau.
\end{equation}
Moreover,
\[
 \|D\widehat h\|_{C^\sigma(B_1)}\leq C,
\]
where $\sigma$ is any H\"older exponent for which the interior gradient
estimate \eqref{interior-input} holds and
$C=C(n,N,p,\sigma,C_\sigma)$. For $\sigma=\sigma_0(n,N,p)$,
we have $C=C(n,N,p)$.
\end{lm}

\begin{proof}
We argue by contradiction. If not, then there would exist $\tau_0>0$,
$\{\Omega_j\}_{j=1}^{\infty}$ and $\{v_j\}_{j=1}^{\infty}$
such that $v_j\in W^{1,p}(\Omega_{j,2};\mathbb R^N)$ is a weak solution of
\[
 \begin{cases}
 \operatorname{div}(|Dv_j|^{p-2}Dv_j)=0 & \text{in }\Omega_{j,2},\\
 v_j=g_j & \text{on }\Gamma_{j,2},
 \end{cases}
\]
with
\[
 \begin{gathered}
 B_2\cap\{x_n>j^{-1}\}\subset\Omega_{j,2}
 \subset B_2\cap\{x_n>-j^{-1}\},\\
 \fint_{\Omega_{j,2}}|Dv_j|^p\,dx\le1,\qquad
 [g_j]_{\operatorname{Lip}(\Gamma_{j,2})}\le j^{-1}.
 \end{gathered}
\]
But we have
\begin{equation*}\tag{\ref*{en:flat-estimate}\( {}^\prime\)}\label{en:flat-failure}
 \left(\fint_{\Omega_{j,1}}|Dv_j-D\widehat h|^p\,dx\right)^{1/p}>\tau_0
\end{equation*}
for any weak solution $h\in W^{1,p}(B_2^+;\mathbb R^N)$ of
\[
 \begin{cases}
 \operatorname{div}(|Dh|^{p-2}Dh)=0 & \text{in }B_2^+,\\
 h=0 & \text{on }T_2
 \end{cases}
 \qquad\text{with}\qquad
 \fint_{B_2^+}|Dh|^p\,dx\le1.
\]

Let $G_j\in W^{1,\infty}(B_2;\mathbb R^N)$ be such that
\[
 G_j|_{\Gamma_{j,2}}=g_j,\qquad
 \|DG_j\|_{L^\infty(B_2)}
 \le\sqrt{N}\,[g_j]_{\operatorname{Lip}(\Gamma_{j,2})}\le\sqrt{N}/j.
\]
Now we extend $v_j-G_j$ by zero to $B_2$ and still denote it by
$v_j-G_j$. Since $v_j-G_j=0$ in
$B_2\cap\{x_n<-1/4\}$, we have by Poincar\'e's inequality
\[
 \|v_j-G_j\|_{W^{1,p}(B_2)}
 \le C\|Dv_j-DG_j\|_{L^p(\Omega_{j,2})}\le C.
\]
Consequently, there exists a subsequence, which we still denote by
$\{v_j\}$, such that
\[
 \begin{aligned}
 v_j-G_j&\rightharpoonup h &&\text{in }W^{1,p}(B_2),\\
 v_j-G_j&\longrightarrow h &&\text{in }L^p(B_2),\\
 \mathbf1_{\Omega_j}Dv_j&\rightharpoonup Dh &&\text{in }L^p(B_2),\\
 \mathbf1_{\Omega_j}|Dv_j|^{p-2}Dv_j&\rightharpoonup \xi
       &&\text{in }L^{p/(p-1)}(B_2).
 \end{aligned}
\]
It follows from $\Omega_{j,2}\subset B_2\cap\{x_n>-j^{-1}\}$
that $h=0$ and $\xi=0$ in $B_2^-$. Hence $h=0$ on $T_2$ and
$\fint_{B_2^+}|Dh|^p\,dx\leq1$.

We now claim that $h$ is a weak solution of
\[
 \operatorname{div}(|Dh|^{p-2}Dh)=0\quad\text{in }B_2^+.
\]
Indeed, for any $\varphi\in C_c^\infty(B_2^+;\mathbb R^N)$,
$\operatorname{supp}\varphi\subset\Omega_{j,2}$ for all sufficiently large $j$.
It follows that
\[
 \int_{B_2^+}\xi:D\varphi\,dx
 =\lim_{j\to\infty}\int_{\Omega_{j,2}}|Dv_j|^{p-2}Dv_j:D\varphi\,dx=0.
\]
Let $0\le\eta\in C_c^\infty(B_2)$. Taking $\varphi=\eta h$, we obtain
\[
 \int_{B_2^+}\eta\,\xi:Dh\,dx
 =-\int_{B_2^+}\xi:(h\otimes D\eta)\,dx.
\]
To prove our claim, it suffices to show that $\xi=|Dh|^{p-2}Dh$
almost everywhere in $B_2^+$. Taking $\eta(v_j-G_j)$ as a test
function in the equation for $v_j$, we have
\[
 \begin{aligned}
 \int_{\Omega_{j,2}}\eta |Dv_j|^p\,dx
 &=\int_{\Omega_{j,2}}|Dv_j|^{p-2}Dv_j:
    \bigl(\eta DG_j-(v_j-G_j)\otimes D\eta\bigr)\,dx\\
 &\longrightarrow -\int_{B_2^+}\xi:(h\otimes D\eta)\,dx
 =\int_{B_2^+}\eta\,\xi:Dh\,dx.
 \end{aligned}
\]
Thus, for any $\varphi\in W^{1,p}(B_2;\mathbb R^N)$, we have by monotonicity
\[
 \begin{aligned}
 0&\le\lim_{j\to\infty}\int_{\Omega_{j,2}}\eta
 \bigl(|Dv_j|^{p-2}Dv_j-|D\varphi|^{p-2}D\varphi\bigr):(Dv_j-D\varphi)\,dx\\
 &=\int_{B_2^+}\eta\bigl(\xi-|D\varphi|^{p-2}D\varphi\bigr):(Dh-D\varphi)\,dx.
 \end{aligned}
\]
Now we take $\varphi(x)=h(x)\pm tHx$, where $t>0$ and
$H\in\mathbb R^{N\times n}$. Dividing by $t$ and letting $t\downarrow0$,
we obtain by the dominated convergence theorem
\[
 \int_{B_2^+}\eta\bigl(\xi-|Dh|^{p-2}Dh\bigr):H\,dx=0.
\]
Since this holds for any such $\eta$ and $H$, we have
$\xi=|Dh|^{p-2}Dh$ almost everywhere in $B_2^+$. This proves our claim.

For $0<s<2$, choose $\eta\in C_c^\infty(B_2)$ with $0\le\eta\le1$
and $\eta=1$ on $B_s$. Then
\[
 \lim_{j\to\infty}\int_{\Omega_{j,2}}\eta |Dv_j|^p\,dx
 =\int_{B_2^+}\eta |Dh|^p\,dx.
\]
Since $\eta^{1/p}\mathbf1_{\Omega_j}Dv_j\rightharpoonup\eta^{1/p}Dh$
in $L^p(B_2)$, the uniform convexity of $L^p$ gives
\begin{equation}\label{en:compact-strong}
 \mathbf1_{\Omega_j}Dv_j\longrightarrow Dh
 \quad\text{strongly in }L^p(B_s).
\end{equation}
Let $\widehat h$ be the odd extension of $h|_{B_2^+}$ to $B_2$.
Since $\widehat h$ is $p$-harmonic in $B_2$, it follows from
\eqref{interior-input} that
\[
 \|D\widehat h\|_{C^\sigma(B_1)}
 \le C\left(\fint_{B_2}|D\widehat h|^p\,dx\right)^{1/p}
 = C\left(\fint_{B_2^+}|Dh|^p\,dx\right)^{1/p}\le C.
\]
Finally, using \eqref{en:compact-strong} and the fact that
$|\Omega_{j,1}\cap B_1^-|\le C/j$, we obtain
\[
 \left(\fint_{\Omega_{j,1}}|Dv_j-D\widehat h|^p\,dx\right)^{1/p}
 \le C\|\mathbf1_{\Omega_j}Dv_j-Dh\|_{L^p(B_1)}+Cj^{-1/p}\longrightarrow0,
\]
which contradicts \eqref{en:flat-failure}.
\end{proof}

\subsection{Nondegenerate excess decay}
Fix $0<\beta<1$ and $0<a_0<a_1$. In the coordinates of
Section~\ref{pre:boundary-geometry}, let $Q=(a\mid b)$ be compatible
with $g$ at the origin.
For $a_0\le|Q|\le a_1$ and $H\in\mathbb R^{N\times n}$,
\[
 \begin{aligned}
 \left.\frac{d}{dt}\right|_{t=0}|Q+tH|^{p-2}(Q+tH)
 &=|Q|^{p-2}H+(p-2)|Q|^{p-4}(Q:H)Q,\\
 |Q|^{p-2}|H|^2+(p-2)|Q|^{p-4}(Q:H)^2
 &\ge \min\{1,p-1\}|Q|^{p-2}|H|^2 .
 \end{aligned}
\]
Dividing the linearized equation by $|Q|^{p-2}$ gives a uniformly
elliptic system with constant coefficients.
If $q\in W^{1,2}(B_R^+;\mathbb R^N)$ is a weak solution of
\[
 \operatorname{div}\!\left(Dq+(p-2)\frac{Q:Dq}{|Q|^2}Q\right)=0\quad\text{in }B_R^+,\qquad
 q=0\quad\text{on }T_R,
\]
then for $0<r<R$,
\begin{equation}\label{linear-estimate}
 \|q\|_{C^2(\overline{B_r^+})}
 \le C(n,N,p,a_0,a_1,r,R)\|q\|_{W^{1,2}(B_R^+)},
 \qquad Dq(0)=(0\mid c).
\end{equation}
By \cite[Lemma~2.3]{Beck} on half-balls centered on $T_R$ and the
interior estimates for systems with constant coefficients, we have
\[
 \|q\|_{W^{2,\infty}(B_{(r+R)/2}^+)}
 \le C\|q\|_{W^{1,2}(B_R^+)}.
\]
Each tangential derivative of $q$ solves the same system and has zero
trace on the plane. Applying the same estimate to these derivatives
on $B_r^+$ gives continuity up to the plane of all second derivatives
with at least one tangential index. Since the coefficient of
$\partial_{nn}q$ satisfies
\[
 I_N+(p-2)\frac{(Qe_n)\otimes(Qe_n)}{|Q|^2}
 \ge \min\{1,p-1\}I_N,
\]
the equation gives the same conclusion for $\partial_{nn}q$.
The zero trace of $q$ gives $Dq(0)=(0\mid c)$.

We next compare $u-Qx$ with a solution of the system linearized at $Q$.
For $1<p<2$, the excess need not control the $L^2$ norm of $Du-Q$.
We first show that the limit of the normalized solutions belongs to
$W^{1,2}(B_2^+)$ and solves the linearized system. The key to
\eqref{en:map-approximation} is a uniform $W^{1,1}(B_1)$ bound for the
normalized integrand in \eqref{en:map-value-convergence}.

\begin{lm}[Approximation Lemma B]\label{en:linearization}
For any $\varepsilon>0$, there exists
$\delta=\delta(n,N,p,\beta,a_0,a_1,\varepsilon)>0$ such that
if $u$ is a weak solution of
\[
 \operatorname{div}(|Du|^{p-2}Du)=0\quad\text{in }\Omega_2,\qquad u=g\quad\text{on }\Gamma_2
\]
with $g(0)=0$ and $D_\Gamma g(0)=(a\mid0)$, and $Q=(a\mid b)$ satisfies
\[
 \begin{gathered}
 a_0\le |Q|\le a_1,\qquad
 0<e_Q^u(2)\le\delta,\\
 K_\Omega\le\delta,\qquad [g-Qx]_{\operatorname{Lip}(\Gamma_2)}\le\delta e_Q^u(2),
 \end{gathered}
\]
then there is a weak solution $h\in W^{1,2}(B_{3/2}^+;\mathbb R^N)$ of
\[
 \operatorname{div}\!\left(Dh+(p-2)\frac{Q:Dh}{|Q|^2}Q\right)=0\quad\text{in }B_{3/2}^+,
 \qquad h=0\quad\text{on }T_{3/2},
\]
such that
\begin{equation}\label{en:map-approximation}
 \frac{1}{e_Q^u(2)}\left(\fint_{\Omega_1}\Phi_Q\bigl(|u-Qx-\widehat h|\bigr)\,dx\right)^{1/2}
     \le \varepsilon,
\end{equation}
where $\widehat h$ is the odd extension of $h$ across $T_{3/2}$.
Moreover,
\begin{equation}\label{en:linear-model-estimate}
 \|Dh\|_{L^\infty(B_1^+)}+\|D^2h\|_{L^\infty(B_1^+)}
     \le C e_Q^u(2),
\end{equation}
where $C$ depends only on $n,N,p,a_0,a_1$.
\end{lm}

\begin{proof}
We argue by contradiction. If not, then there would exist $\varepsilon_0>0$,
$\{\Omega_j\}_{j=1}^{\infty}$, $\{Q_j\}_{j=1}^{\infty}$
and $\{u_j\}_{j=1}^{\infty}$ such that
$u_j\in W^{1,p}(\Omega_{j,2};\mathbb R^N)$ is a weak solution of
\[
 \begin{cases}
 \operatorname{div}(|Du_j|^{p-2}Du_j)=0 & \text{in }\Omega_{j,2},\\
 u_j=g_j & \text{on }\Gamma_{j,2},
 \end{cases}
\]
with
\[
 \begin{gathered}
 K_{\Omega_j}\le j^{-1},\qquad Q_j=(a_j\mid b_j),\qquad
 a_0\le |Q_j|\le a_1,\\
 g_j(0)=0,\qquad D_\Gamma g_j(0)=(a_j\mid0),\\
 0<e_j=e_{Q_j}^{u_j}(2)
 =\left(\fint_{\Omega_{j,2}}(|Q_j|+|Du_j-Q_j|)^{p-2}
                       |Du_j-Q_j|^2\,dx\right)^{1/2}\le j^{-1},\\
 [g_j-Q_jx]_{\operatorname{Lip}(\Gamma_{j,2})}\le e_j/j .
 \end{gathered}
\]
But we have
\begin{equation}\label{en:map-contradiction}
 \frac1{e_j}\left(\fint_{\Omega_{j,1}}
 \Phi_{Q_j}(|u_j-Q_jx-\widehat h|)\,dx\right)^{1/2}>\varepsilon_0
\end{equation}
for any weak solution $h\in W^{1,2}(B_{3/2}^+;\mathbb R^N)$ of
\[
 \begin{cases}
 \displaystyle\operatorname{div}\!\left(Dh+(p-2)\frac{Q_j:Dh}{|Q_j|^2}Q_j\right)=0
 &\text{in }B_{3/2}^+,\\
 h=0 &\text{on }T_{3/2}
 \end{cases}
\]
satisfying
\[
 \|Dh\|_{L^\infty(B_1^+)}+\|D^2h\|_{L^\infty(B_1^+)}\le M e_j,
\]
where $M=M(n,N,p,a_0,a_1)$ is the constant in
\eqref{en:linear-comparison-bound} below.

Since $g_j(0)=0$, we can extend $(g_j-Q_jx)/e_j$ to a function $G_j$ on $B_2$ such that
\[
 \|G_j\|_{W^{1,\infty}(B_2)}
 \le \frac C{e_j}[g_j-Q_jx]_{\operatorname{Lip}(\Gamma_{j,2})}\le C/j.
\]
Let
\[
 v_j(x)=
 \begin{cases}
 \dfrac{u_j(x)-Q_jx}{e_j},&x\in\Omega_{j,2},\\[4pt]
 G_j(x),&x\in B_2\setminus\Omega_{j,2}.
 \end{cases}
\]
Then $v_j\in W^{1,p}(B_2;\mathbb R^N)$, and by \eqref{en:shifted-properties},
\[
 \int_{\{e_j|Dv_j|\le1\}}|Dv_j|^2\,dx
 +\frac1{e_j}\int_{\{e_j|Dv_j|>1\}}|Dv_j|\,dx
 \le\frac C{e_j^2}\int_{B_2}\Phi_{Q_j}(e_j|Dv_j|)\,dx\le C.
\]
Since $v_j=G_j$ in $B_2\cap\{x_n<-1/4\}$ for large $j$,
Poincar\'e's inequality gives $\|v_j\|_{W^{1,1}(B_2)}\le C$.
Consequently, there exists a subsequence, which we still denote by
$\{v_j\}$, such that
\[
 \begin{aligned}
 v_j&\longrightarrow v &&\text{in }L^1(B_2)\text{ and almost everywhere in }B_2,\\
 \mathbf1_{\{e_j|Dv_j|>1\}}Dv_j&\longrightarrow0 &&\text{in }L^1(B_2),\\
 \mathbf1_{\{e_j|Dv_j|\le1\}}Dv_j&\rightharpoonup Dv &&\text{in }L^2(B_2).
 \end{aligned}
\]
Here the last limit follows from the first two in the sense of distributions.
Since $v_j=G_j$ on each compact subset of $B_2^-$ for all sufficiently large $j$,
we have
\[
 v=0\quad\text{in }B_2^-,\qquad v=0\quad\text{on }T_2,\qquad
 \|v\|_{W^{1,2}(B_2)}\le C.
\]

Since $a_0\le |Q_j|\le a_1$, passing to a further subsequence if
necessary, we may assume that $Q_j\to Q_*$ with $a_0\le |Q_*|\le a_1$.

We now claim that $v$ is a weak solution of
\[
 \operatorname{div}\!\left(Dv+(p-2)\frac{Q_*:Dv}{|Q_*|^2}Q_*\right)=0
 \quad\text{in }B_2^+.
\]
Indeed, let $D$ be any ball such that $D\Subset B_2^+$.
For all sufficiently large $j$,
$D\Subset\Omega_{j,2}$. Since $\int_{\Omega_{j,2}}|Du_j|^p\,dx\le C$,
the interior estimate \eqref{interior-input} gives
$\|Du_j\|_{L^\infty(D)}\le C_D$.
It follows from $a_0\le |Q_j|\le a_1$ and \eqref{en:shifted-monotonicity} that
\[
 \int_D\left(|Dv_j|^2+
 \left|\frac{|Du_j|^{p-2}Du_j-|Q_j|^{p-2}Q_j}{e_j}\right|^2\right)dx
 \le \frac{C_D}{e_j^2}\int_D\Phi_{Q_j}(|Du_j-Q_j|)\,dx\le C_D.
\]
Using Poincar\'e's inequality and Rellich's theorem, we can extract
a subsequence such that
\[
 \begin{aligned}
 v_j&\longrightarrow v &&\text{in }L^2(D),\\
 Dv_j&\rightharpoonup Dv &&\text{in }L^2(D),\\
 \frac{|Du_j|^{p-2}Du_j-|Q_j|^{p-2}Q_j}{e_j}
 &\rightharpoonup \xi &&\text{in }L^2(D).
 \end{aligned}
\]
For any $\varphi\in C_c^\infty(D;\mathbb R^N)$,
\[
 \int_D\xi:D\varphi\,dx
 =\lim_{j\to\infty}\int_D
 \frac{|Du_j|^{p-2}Du_j-|Q_j|^{p-2}Q_j}{e_j}:D\varphi\,dx=0.
\]
For $0\le\eta\in C_c^\infty(D)$, taking $\eta v_j$ and $\eta v$
as test functions in the respective equations, we obtain
\[
 \begin{aligned}
 &\int_D\eta\,
 \frac{|Du_j|^{p-2}Du_j-|Q_j|^{p-2}Q_j}{e_j}:Dv_j\,dx\\
 &\quad=-\int_D
 \frac{|Du_j|^{p-2}Du_j-|Q_j|^{p-2}Q_j}{e_j}:(v_j\otimes D\eta)\,dx\\
 &\quad\longrightarrow-\int_D\xi:(v\otimes D\eta)\,dx\\
 &\quad=\int_D\eta\,\xi:Dv\,dx.
 \end{aligned}
\]
For $\varphi\in C^\infty(\overline D;\mathbb R^N)$, Taylor's formula gives,
uniformly in $D$,
\[
 \frac{|Q_j+e_jD\varphi|^{p-2}(Q_j+e_jD\varphi)-|Q_j|^{p-2}Q_j}{e_j}
 \longrightarrow |Q_*|^{p-2}D\varphi+(p-2)|Q_*|^{p-4}(Q_*:D\varphi)Q_*.
\]
Since $Du_j=Q_j+e_jDv_j$ in $D$, we obtain by monotonicity
\[
 \begin{aligned}
 0&\le\lim_{j\to\infty}\int_D\eta\,
 \frac{|Du_j|^{p-2}Du_j-|Q_j+e_jD\varphi|^{p-2}(Q_j+e_jD\varphi)}{e_j}
 :(Dv_j-D\varphi)\,dx\\
 &=\int_D\eta\bigl(\xi-|Q_*|^{p-2}D\varphi
 -(p-2)|Q_*|^{p-4}(Q_*:D\varphi)Q_*\bigr):(Dv-D\varphi)\,dx.
 \end{aligned}
\]
By continuity, the last inequality holds for every
$\varphi\in W^{1,2}(D;\mathbb R^N)$. Taking $\varphi(x)=v(x)\pm tHx$,
where $H\in\mathbb R^{N\times n}$, dividing by $t>0$ and letting
$t\downarrow0$ as in the proof of Lemma~\ref{en:flat-comparison}, we obtain
\[
 \xi=|Q_*|^{p-2}Dv+(p-2)|Q_*|^{p-4}(Q_*:Dv)Q_*
 \quad\text{almost everywhere in }D.
\]
Since $D\Subset B_2^+$ was arbitrary, our claim follows.

It follows from \eqref{linear-estimate} and $v=0$ in $B_2^-$ that
$v$ is Lipschitz in $B_1$. Thus, by \eqref{en:shifted-properties},
\[
 \int_{B_1}\Phi_{Q_j}(e_j|Dv_j-Dv|)\,dx\le Ce_j^2.
\]
On $B_1\cap\{x_n<-1/4\}$ we have $|v_j-v|=|G_j|\le C/j$ for large $j$.
By Poincar\'e's inequality, the chain rule and \eqref{en:shifted-properties},
\[
 \begin{aligned}
 \|\Phi_{Q_j}(e_j|v_j-v|)\|_{W^{1,1}(B_1)}
 &\le C e_j^2/j^2+C\int_{B_1}\Phi'_{Q_j}(e_j|v_j-v|)\,e_j|Dv_j-Dv|\,dx\\
 &\le \tfrac12\int_{B_1}\Phi_{Q_j}(e_j|v_j-v|)\,dx+Ce_j^2.
 \end{aligned}
\]
Consequently,
\[
 \left\|\frac{\Phi_{Q_j}(e_j|v_j-v|)}{e_j^2}\right\|_{W^{1,1}(B_1)}\le C,
 \qquad
 \frac{\Phi_{Q_j}(e_j|v_j-v|)}{e_j^2}\longrightarrow0
 \quad\text{almost everywhere in }B_1.
\]
By Rellich's theorem,
\begin{equation}\label{en:map-value-convergence}
 \frac1{e_j^2}\int_{B_1}\Phi_{Q_j}(e_j|v_j-v|)\,dx\longrightarrow0.
\end{equation}

Now let $q_j\in W^{1,2}(B_{3/2}^+;\mathbb R^N)$ be the weak solution of
\[
 \begin{cases}
 \displaystyle\operatorname{div}\!\left(Dq_j+(p-2)\frac{Q_j:Dq_j}{|Q_j|^2}Q_j\right)=0
 &\text{in }B_{3/2}^+,\\
 q_j=v &\text{on }\partial B_{3/2}^+.
 \end{cases}
\]
Subtracting the equations for $q_j$ and $v$ and testing with $q_j-v$, we obtain
\[
 \begin{aligned}
 \|Dq_j-Dv\|_{L^2(B_{3/2}^+)}
 &\le C\left\|\frac{Q_j:Dv}{|Q_j|^2}Q_j
             -\frac{Q_*:Dv}{|Q_*|^2}Q_*\right\|_{L^2(B_{3/2}^+)}\\
 &\le C|Q_j-Q_*|\,\|Dv\|_{L^2(B_{3/2}^+)}\longrightarrow0.
 \end{aligned}
\]
Hence $q_j\to v$ in $W^{1,2}(B_{3/2}^+)$. Since
$\|v\|_{W^{1,2}(B_2)}\le C$, it follows from \eqref{linear-estimate} that
\begin{equation}\label{en:linear-comparison-bound}
 \|Dq_j\|_{L^\infty(B_1^+)}+\|D^2q_j\|_{L^\infty(B_1^+)}
 \le C\|q_j\|_{W^{1,2}(B_{3/2}^+)}\le M.
\end{equation}
In particular, $q_j\to v$ uniformly in $B_1^+$. Since $v=0$ in $B_1^-$
and $q_j=0$ on $T_{3/2}$, we have
\[
 \|v-\widehat q_j\|_{L^\infty(\Omega_{j,1})}
 \le \|v-q_j\|_{L^\infty(B_1^+)}+M K_{\Omega_j}\longrightarrow0.
\]
Finally, taking $h=e_jq_j$ in \eqref{en:map-contradiction} and
using \eqref{en:shifted-properties} and \eqref{en:map-value-convergence},
we obtain for all sufficiently large $j$
\[
 \begin{aligned}
 \varepsilon_0^2
 &<\frac1{e_j^2}\fint_{\Omega_{j,1}}
      \Phi_{Q_j}(|u_j-Q_jx-e_j\widehat q_j|)\,dx\\
 &\le \frac C{e_j^2}\int_{B_1}\Phi_{Q_j}(e_j|v_j-v|)\,dx
       +C\|v-\widehat q_j\|_{L^\infty(\Omega_{j,1})}^2\longrightarrow0,
 \end{aligned}
\]
which is a contradiction.
\end{proof}

The linear comparison changes only the normal slope. The quadratic
Taylor remainder contributes at most $C\theta e_Q^u(2)$ to the excess
at radius $2\theta$. Since $\beta<1$, we may choose $\theta$ so that
$C\theta\leq\tfrac14\theta^\beta$.

\begin{lm}[Nondegenerate excess decay]\label{en:key}
There exist universal constants $\theta\in(0,1/8)$, $\delta>0$, and $C>0$,
depending only on $n,N,p,\beta,a_0,a_1$,
such that if $u$ solves \eqref{local-problem} in $\Omega_2$ with $u=g$ on
$\Gamma_2$, $D_\Gamma g(0)=(a\mid0)$, and $Q=(a\mid b)$ satisfies
\[
 a_0\le |Q|\le a_1,\qquad
 e_Q^u(2)+[g-ax']_{C^{1,\beta}(\Gamma_2)}+K_\Omega\le\delta,
\]
then there is a matrix $Q'=(a\mid b')$, $b'\in\mathbb R^N$, such that
\begin{equation}\label{en:excess-estimate}
 e_{Q'}^u(2\theta)\le\tfrac12\theta^\beta e_Q^u(2)
 +C\bigl([g-ax']_{C^{1,\beta}(\Gamma_2)}+K_\Omega\bigr).
\end{equation}
Moreover,
\begin{equation}\label{en:slope-increment}
 |Q'-Q|\le C e_Q^u(2),\qquad
 (1-\theta)|Q|\le |Q'|\le(1+\theta)|Q|.
\end{equation}
\end{lm}

\begin{proof}
We choose $\theta\in(0,1/8)$ and $\varepsilon\in(0,1)$ below.
Let $\delta_\varepsilon$ be the constant in Lemma~\ref{en:linearization}
and $M$ the constant in \eqref{en:linear-model-estimate}. Take
\[
 0<\delta\le\min\{2^{-\beta},\delta_\varepsilon,\theta a_0/M\}.
\]
If $e_Q^u(2)=0$, take $Q'=Q$. Suppose $e_Q^u(2)>0$.

Since $D_\Gamma(g-ax')(0)=0$, \eqref{geometry} and \eqref{extensions}
give, for $P=(a\mid c)$ with $|P|\le2a_1$ and $0<r\le2$,
\[
 [g-Px]_{\operatorname{Lip}(\Gamma_r)}
 \le [g-ax']_{\operatorname{Lip}(\Gamma_r)}
      +|c|[x_n]_{\operatorname{Lip}(\Gamma_r)}
 \le Cr^\beta\bigl([g-ax']_{C^{1,\beta}(\Gamma_2)}+K_\Omega\bigr).
\]
If $[g-Qx]_{\operatorname{Lip}(\Gamma_2)}>\delta_\varepsilon e_Q^u(2)$,
take $Q'=Q$. By the volume bounds,
\[
 \begin{aligned}
 e_Q^u(2\theta)
 &\le C\theta^{-n/2}e_Q^u(2)
 \le C\theta^{-n/2}\delta_\varepsilon^{-1}[g-Qx]_{\operatorname{Lip}(\Gamma_2)}\\
 &\le C\theta^{-n/2}\delta_\varepsilon^{-1}
       \bigl([g-ax']_{C^{1,\beta}(\Gamma_2)}+K_\Omega\bigr).
 \end{aligned}
\]

If $[g-Qx]_{\operatorname{Lip}(\Gamma_2)}\le\delta_\varepsilon e_Q^u(2)$,
let $h$ be given by Lemma~\ref{en:linearization} and take $Q'=Q+Dh(0)$.
Since $h=0$ on $T_{3/2}$, \eqref{en:linear-model-estimate} gives
\[
 \begin{gathered}
 D_{x'}h(0)=0,\qquad Q'=(a\mid b'),\qquad
 |Q'-Q|\le M e_Q^u(2)\le\theta|Q|,\\
 |\widehat h(x)-Dh(0)x|\le C e_Q^u(2)|x|^2\qquad(x\in B_1).
 \end{gathered}
\]
In particular, $\Phi_{Q'}\asymp\Phi_Q$ since $|Q|/2\le|Q'|\le2|Q|$.
On $\Omega_{4\theta}$ we have
\[
 u-Q'x=(u-Qx-\widehat h)+(\widehat h-Dh(0)x),\qquad
 \frac{|\Omega_1|}{|\Omega_{4\theta}|}\le C\theta^{-n}.
\]
By \eqref{en:shifted-properties} and \eqref{en:map-approximation},
\[
 \begin{aligned}
 \fint_{\Omega_{4\theta}}\Phi_{Q'}\!\left(\frac{|u-Q'x|}{2\theta}\right)dx
 &\le C\theta^{-(n+m)}
       \fint_{\Omega_1}\Phi_Q(|u-Qx-\widehat h|)\,dx
       +C\theta^2 e_Q^u(2)^2\\
 &\le C\bigl(\theta^{-(n+m)}\varepsilon^2+\theta^2\bigr)e_Q^u(2)^2 .
 \end{aligned}
\]
Apply Lemma~\ref{en:boundary-caccioppoli} to $u(2\theta y)/(2\theta)$
with $P=Q'$. Since $a_0/2\le|Q'|\le2a_1$, the bound for
$[g-Q'x]_{\operatorname{Lip}(\Gamma_{4\theta})}$ gives
\[
 \begin{aligned}
 e_{Q'}^u(2\theta)
 &\le C\bigl(\theta+\theta^{-(n+m)/2}\varepsilon\bigr)e_Q^u(2)
     +C\Phi_{Q'}\bigl([g-Q'x]_{\operatorname{Lip}(\Gamma_{4\theta})}\bigr)^{1/2}\\
 &\le C\bigl(\theta+\theta^{-(n+m)/2}\varepsilon\bigr)e_Q^u(2)
     +C\theta^\beta\bigl([g-ax']_{C^{1,\beta}(\Gamma_2)}+K_\Omega\bigr).
 \end{aligned}
\]
Since $\beta<1$, choose first $\theta$ and then $\varepsilon$ so that
\[
 C\theta\leq\tfrac14\theta^\beta,\qquad
 C\theta^{-(n+m)/2}\varepsilon\leq\tfrac14\theta^\beta.
\]
This gives
\eqref{en:excess-estimate} and \eqref{en:slope-increment} in both cases.
\end{proof}

For $0<s\le2$, rescale by $x=(s/2)y$. By \eqref{pre:geometry-scaling},
the new flatness constant and boundary $C^{1,\beta}$ seminorm are $(s/2)^\beta$
times the original ones.
Thus if $u$ solves \eqref{local-problem} in $\Omega_s$, $Q=(a\mid b)$ is compatible at the origin, $a_0\le |Q|\le a_1$, and
\[
 e_Q^u(s)+s^\beta\bigl([g-ax']_{C^{1,\beta}(\Gamma_s)}+K_\Omega\bigr)\le\delta,
\]
Lemma~\ref{en:key} gives $Q'=(a\mid b')$ with
\begin{equation}\label{en:rescaled-excess}
 \begin{aligned}
 e_{Q'}^u(\theta s)&\le\tfrac12\theta^\beta e_Q^u(s)+Cs^\beta\bigl([g-ax']_{C^{1,\beta}(\Gamma_s)}+K_\Omega\bigr),\\
 |Q'-Q|&\le C e_Q^u(s).
 \end{aligned}
\end{equation}

\begin{crl}[Excess decay at nondegenerate slopes]\label{en:decay}
There exist $\delta\in(0,1)$ and $C>0$,
depending only on $n,N,p,\beta,a_0,a_1$, such that if $0<R\le2$,
$u$ solves \eqref{local-problem} in $\Omega_R$ with $u=g$ on $\Gamma_R$,
and $Q_0=(a\mid b_0)$ is compatible with $g$ at the origin and satisfies
\[
 a_0\leq |Q_0|\leq a_1,\qquad
 \left(\fint_{\Omega_R}|Du-Q_0|^p\right)^{1/p}
 +R^\beta\bigl([g-ax']_{C^{1,\beta}(\Gamma_R)}+K_\Omega\bigr)\leq\delta,
\]
then there exists a matrix $Q_\infty=(a\mid b_\infty)$, $b_\infty\in\mathbb R^N$,
such that for every $0<r\leq R$,
\begin{equation}\label{en:decay-conclusion}
 e_{Q_\infty}^u(r)\leq C\left(\frac rR\right)^{\beta}
 \left[e_{Q_0}^u(R)+R^\beta
 \bigl([g-ax']_{C^{1,\beta}(\Gamma_R)}+K_\Omega\bigr)\right].
\end{equation}
The matrix $Q_\infty$ satisfies
\[
 \frac{a_0}{2}\leq |Q_\infty|\leq 2a_1,\qquad
 |Q_\infty-Q_0|\leq C\left[e_{Q_0}^u(R)+R^\beta
 \bigl([g-ax']_{C^{1,\beta}(\Gamma_R)}+K_\Omega\bigr)\right].
\]
In particular, $\sup_{0<r\leq R}E(r)\leq C$.
\end{crl}
\begin{proof}
By \eqref{en:shifted-properties} and H\"older's inequality,
$e_{Q_0}^u(R)^2\leq C(\delta^2+\delta^p)$.
Apply Lemma~\ref{en:key} with lower bound $a_0/2$ and upper bound $2a_1$,
and let $\theta,\delta_*,C_*$ be its constants.

The factor $\theta^\beta$ in \eqref{en:rescaled-excess}
allows us to divide the excess by $r^\beta$ and still retain a contraction
factor of $1/2$.
Set $r_j=R\theta^j$. As long as
\[
 a_0/2\leq |Q_j|\leq2a_1,\qquad
 e_{Q_j}^u(r_j)+r_j^\beta
 \bigl([g-ax']_{C^{1,\beta}(\Gamma_R)}+K_\Omega\bigr)\leq\delta_*,
\]
\eqref{en:rescaled-excess} gives $Q_{j+1}=(a\mid b_{j+1})$ with
\[
 \begin{aligned}
 \frac{e_{Q_{j+1}}^u(r_{j+1})}{r_{j+1}^\beta}
 &\leq\frac12\frac{e_{Q_j}^u(r_j)}{r_j^\beta}
 +\frac{C_*}{\theta^\beta}
 \bigl([g-ax']_{C^{1,\beta}(\Gamma_R)}+K_\Omega\bigr),\\
 |Q_{j+1}-Q_j|&\leq C_* e_{Q_j}^u(r_j).
 \end{aligned}
\]
Iterating the first inequality gives
\[
 e_{Q_j}^u(r_j)\leq\theta^{j\beta}
 \left[e_{Q_0}^u(R)+\frac{2C_*}{\theta^\beta}R^\beta
 \bigl([g-ax']_{C^{1,\beta}(\Gamma_R)}+K_\Omega\bigr)\right].
\]
Hence
\[
 e_{Q_j}^u(r_j)+r_j^\beta\bigl([g-ax']_{C^{1,\beta}(\Gamma_R)}+K_\Omega\bigr)
 +|Q_j-Q_0|\leq C(\delta+\delta^{p/2}).
\]
Choose $\delta$ so that the right-hand side is at most
$\min\{\delta_*,a_0/2,a_1\}$. The induction then holds for all $j$.
Summing the increments from $j$ onwards gives $Q_j\to Q_\infty=(a\mid b_\infty)$ and
\[
 |Q_\infty-Q_j|\leq C\theta^{j\beta}
 \left[e_{Q_0}^u(R)+R^\beta
 \bigl([g-ax']_{C^{1,\beta}(\Gamma_R)}+K_\Omega\bigr)\right].
\]
For $r_{j+1}<r\leq r_j$, \eqref{geometry} and \eqref{en:shifted-properties} give
\[
 e_{Q_\infty}^u(r)\leq C e_{Q_\infty}^u(r_j)
 \leq C\bigl(e_{Q_j}^u(r_j)+|Q_\infty-Q_j|\bigr).
\]
Since $\theta^j<r/(\theta R)$, this proves \eqref{en:decay-conclusion}.

Finally, $t^p\leq C(1+\Phi_{Q_\infty}(t))$
for $a_0/2\le |Q_\infty|\le2a_1$, so
\[
 \fint_{\Omega_r}|Du|^p\leq C(1+e_{Q_\infty}^u(r)^2)\leq C
 \qquad(0<r\leq R).
\]
\end{proof}

\section{The local boundary gradient bound}\label{sec:gradient}

Take the normalized boundary problem of Section~\ref{pre:boundary-geometry}
on $\Omega_2$ and fix $\kappa=1/8$. Let $\theta$ and $H$ be as in the
proof of Corollary~\ref{grad:averages}, where we normalize $u$ and $g$.
If $E(2r)\le H$, the volume ratio gives $E(2\theta r)\le C_\theta H$.
If $E(2r)>H$, we apply Lemma~\ref{grad:affine} to $u(ry)/(rE(2r))$.
If the resulting slope $Q$ satisfies $|Q|\le\kappa$, then
$E(2\theta r)\le E(2r)/2$, and we repeat the argument.
At the first scale where $E(2r)>H$ and $|Q|>\kappa$,
Corollary~\ref{en:decay} gives $\sup_{0<s\le2\theta r}E(s)\le C E(2r)$.

\begin{lm}[$L^p$ affine approximation]\label{grad:affine}
For any $0<\varepsilon<1$, there exist $0<\theta<1/16$ and
$0<\delta_*<1$, depending only on $n,N,p,\beta,\varepsilon$,
such that if $u$ solves \eqref{local-problem} in $\Omega_2$ with
$u=g$ on $\Gamma_2$ and
\[
 E(2)\leq1,\qquad
 \|D_\Gamma g\|_{L^\infty(\Gamma_2)}
 +[g]_{C^{1,\beta}(\Gamma_2)}+K_\Omega\leq\delta_*,
\]
then there is a compatible matrix $Q=(a\mid b)$ such that
\begin{equation}\label{flat-comparison-gradient}
 \left(\fint_{\Omega_{2\theta}}|Du-Q|^p\right)^{1/p}
       +(2\theta)^\beta\bigl([g-ax']_{C^{1,\beta}(\Gamma_2)}+K_\Omega\bigr)\leq\varepsilon .
\end{equation}
Moreover, $|Q|\leq A$ for a constant $A=A(n,N,p)>1$.
\end{lm}

\begin{proof}
At radius $2$, \eqref{pre:boundary-flatness} gives the two inclusions in
\eqref{en:compact-hyp} with $\delta=2^{1+\beta}K_\Omega\le4\delta_*$. Also,
\[
 \fint_{\Omega_2}|Du|^p\,dx=E(2)^p\le1,\qquad
 [g]_{\operatorname{Lip}(\Gamma_2)}
 \le \|D_\Gamma g\|_{L^\infty(\Gamma_2)}+4^\beta[g]_{C^{1,\beta}(\Gamma_2)}
 \le4\delta_* .
\]
By \eqref{geometry} and the bound on $D_\Gamma g$,
\[
 |a|+[g-ax']_{C^{1,\beta}(\Gamma_2)}+K_\Omega
 \le |a|+[g]_{C^{1,\beta}(\Gamma_2)}+(1+C|a|)K_\Omega\le C\delta_* .
\]

Use Lemma~\ref{en:flat-comparison} with the fixed interior exponent
$\sigma_0=\sigma_0(n,N,p)$ from Section~\ref{pre:interior-section}.
Set $A=1+C$, where $C=C(n,N,p)$ bounds $\|D\widehat h\|_{C^{\sigma_0}(B_1)}$.
Choose $\theta$, then $\tau$, and finally $\delta_*$ so that
\[
 A(2\theta)^{\sigma_0}+C\theta^{-n/p}\tau+C\delta_*\leq\varepsilon,
 \qquad 4\delta_*\le\delta(n,N,p,\tau).
\]
For $h$ given by Lemma~\ref{en:flat-comparison}, write
$D\widehat h(0)=(0\mid b)$ and take $Q=(a\mid b)$. Since
$|a|\leq\delta_*$, we have $|Q|\leq A$. By \eqref{en:flat-estimate}, the $C^{\sigma_0}$ bound for $D\widehat h$,
and the volume lower bound in \eqref{geometry},
\[
 \begin{aligned}
 \left(\fint_{\Omega_{2\theta}}|Du-Q|^p\,dx\right)^{1/p}
 &\leq \left(\frac{|\Omega_1|}{|\Omega_{2\theta}|}\right)^{1/p}
       \tau+A(2\theta)^{\sigma_0}+|a|\\
 &\leq C\theta^{-n/p}\tau+A(2\theta)^{\sigma_0}+|a|.
 \end{aligned}
\]
Adding $(2\theta)^\beta\bigl([g-ax']_{C^{1,\beta}(\Gamma_2)}+K_\Omega\bigr)$ gives \eqref{flat-comparison-gradient}.
\end{proof}

\begin{crl}[Uniform bounds for the $L^p$ averages of $Du$]\label{grad:averages}
Suppose $u$ solves \eqref{local-problem} in $\Omega_2$ with
$g\in C^{1,\beta}(\Gamma_2;\mathbb R^N)$. There exist $\delta>0$
and $C>0$, depending only on $n,N,p,\beta$, such that
$K_\Omega\le\delta$ implies
\begin{equation}\label{boundary-averages}
 \sup_{0<s\leq1}E(s)\leq C\bigl(
 E(2)+\|D_\Gamma g\|_{L^\infty(\Gamma_2)}
               +[g]_{C^{1,\beta}(\Gamma_2)}\bigr).
\end{equation}
\end{crl}

\Needspace{14\baselineskip}
\begin{proof}
Let $\delta_0$ be the threshold in Corollary~\ref{en:decay}
for $a_0=\kappa$ and $a_1=A$, where $A$ is given by Lemma~\ref{grad:affine}.
Take $\theta,\delta_*$ from that lemma for
$\varepsilon=\min\{1/4,\delta_0\}$. Set $\delta=\delta_*/2$ and
$H=2/\delta_*$. Divide $u$ and $g$ by
$E(2)+\|D_\Gamma g\|_{L^\infty(\Gamma_2)}+[g]_{C^{1,\beta}(\Gamma_2)}$
if this sum is positive. If the sum is zero, $E(s)=0$ for all $s\leq2$.

Set $r_j=\theta^j$ and $\lambda_j=E(2r_j)$. For $\lambda_j>H$, let
\[
 u_j(y)=\frac{u(r_jy)}{r_j\lambda_j},\qquad
 g_j(y)=\frac{g(r_jy)}{r_j\lambda_j},\qquad
 \Omega^{(j)}=r_j^{-1}\Omega .
\]
By \eqref{pre:geometry-scaling}, $K_{\Omega^{(j)}}=r_j^\beta K_\Omega$, and
\[
 \left(\fint_{\Omega^{(j)}\cap B_2}|Du_j|^p\right)^{1/p}=1,\qquad
 \|D_\Gamma g_j\|_\infty+[g_j]_{C^{1,\beta}}+K_{\Omega^{(j)}}
 \leq\lambda_j^{-1}+r_j^\beta K_\Omega\leq\delta_*.
\]
For $\lambda_j>H$, let $Q_j$ be the matrix given by
Lemma~\ref{grad:affine} for $u_j$, compatible with $g_j$
at the origin. If $|Q_j|\le\kappa$, then
Minkowski's inequality and \eqref{flat-comparison-gradient} give
$\lambda_{j+1}/\lambda_j\le|Q_j|+\varepsilon\le3/8$.
Combining this with the volume bound \eqref{geometry} when
$\lambda_j\le H$, we obtain
\[
 \lambda_{j+1}\leq
 \begin{cases}
 C_\theta H, & \lambda_j\leq H,\\
 \lambda_j/2, & \lambda_j>H,\quad |Q_j|\leq\kappa .
 \end{cases}
\]
Let $k$ be the first index with $\lambda_k>H$ and $|Q_k|>\kappa$,
and take $k=\infty$ if there is no such index. Since $\lambda_0\le1$,
induction and \eqref{geometry} give
\[
 \lambda_j\leq C_\theta H\quad(j\leq k),\qquad
 E(s)\leq C_\theta\lambda_j\quad(2r_{j+1}<s\leq2r_j,\ j\leq k).
\]
If $k<\infty$, then \eqref{flat-comparison-gradient} and
$\kappa<|Q_k|\le A$ allow us to apply Corollary~\ref{en:decay} to
$u_k$ at radius $2\theta$ with initial slope $Q_k$. In the original variables this gives
\[
 \sup_{0<s\leq2r_{k+1}}E(s)\leq C\lambda_k\leq CH .
\]
Undoing the normalization proves \eqref{boundary-averages}.
\end{proof}

\begin{proof}[Proof of Theorem~\ref{gradient-proposition}]
Fix $0<R<\min\{r_*/4,1/8\}$ with $R^\beta K_\Omega\leq\delta$.
For each $z\in\partial\Omega$ with $B_{4R}(z)\subset B_2$, choose an
orthogonal matrix $R_z$ with $R_z e_n=n_z$. Apply
Corollary~\ref{grad:averages} to $(u(z+RR_z y)-g(z))/R$ and scale back to get
\begin{equation}\label{grad:local-averages}
 \sup_{0<s\leq R}E_z(s)\leq C\bigl(E_z(2R)
    +\|D_\Gamma g\|_{L^\infty(\Gamma_{2R}(z))}
    +R^\beta[g]_{C^{1,\beta}(\Gamma_{2R}(z))}\bigr).
\end{equation}

Write $M=\|Du\|_{L^p(\Omega_2)}+\|g\|_{C^{1,\beta}(\Gamma_2)}$.
The volume lower bound gives
$E_z(2R)\leq CR^{-n/p}\|Du\|_{L^p(\Omega_2)}$.
For the estimate in terms of $u$, take
$M=\|u\|_{L^\infty(\Omega_2)}+\|g\|_{C^{1,\beta}(\Gamma_2)}$.
Applying Corollary~\ref{en:caccioppoli} to $u(z+2Ry)/(2R)$, we obtain
\begin{equation}\label{basic-caccioppoli}
 E_z(2R)\le C\left((2R)^{-1}\|u-g(z)\|_{L^\infty(\Omega_{4R}(z))}
     +[g]_{\operatorname{Lip}(\Gamma_{4R}(z))}\right)\le CM .
\end{equation}
Thus \eqref{grad:local-averages} gives
$\sup_{0<s\leq R}E_z(s)\leq CM$ in either case.

For $x\in\Omega_1$, let $\ell=\operatorname{dist}(x,\partial\Omega)$.
If $\ell<R/2$ and $z$ is a nearest boundary point, then
$B_{4R}(z)\subset B_2$ and $B_{\ell/2}(x)\subset\Omega_{2\ell}(z)$.
By \eqref{interior-input} with $\sigma=\sigma_0$,
\[
 |Du(x)|\leq C\left(\fint_{B_{\ell/2}(x)}|Du|^p\right)^{1/p}
 \leq CE_z(2\ell)\leq CM .
\]
If $\ell\ge R/2$, then $B_{R/2}(x)\subset\Omega_2$.
By \eqref{interior-input} with $\sigma=\sigma_0$,
\[
 |Du(x)|\le C\left(\fint_{B_{R/4}(x)}|Du|^p\,dx\right)^{1/p}\le CM.
\]
For the bound in terms of $u$, the last inequality follows from
Corollary~\ref{en:caccioppoli} on $B_{R/2}(x)$ with $c=0$.
\end{proof}

In normalized boundary coordinates, let $0<s\le1$ and $g(0)=0$.
Let $G$ be a $C^{1,\beta}$ extension of $g$ from $\Gamma_{2s}$ to
$B_{2s}$ with $DG(0)=(a\mid0)$. Theorem~\ref{gradient-proposition} gives
\begin{equation}\label{gradient-bound}
 \|Du\|_{L^\infty(\Omega_s)}
 \leq C_G\left((2s)^{-1}\|u\|_{L^\infty(\Omega_{2s})}
                       +|a|+(2s)^\beta[DG]_{C^\beta(B_{2s})}\right).
\end{equation}
Indeed, $D_\Gamma g(z)=DG(z)(I-n_z\otimes n_z)$ on $\Gamma_{2s}$.
By Taylor's formula for $G$ and the last two estimates in \eqref{geometry},
\[
 [g]_{C^{1,\beta}(\Gamma_{2s})}
 \le C\bigl([DG]_{C^\beta(B_{2s})}
       +K_\Omega\|DG\|_{L^\infty(B_{2s})}\bigr).
\]
Since $G(0)=0$ and $DG(0)=(a\mid0)$, \eqref{pre:geometry-scaling}
gives, for $g_s(y)=g(sy)/s$,
\[
 \|g_s\|_{C^{1,\beta}(\partial(s^{-1}\Omega)\cap B_2)}
 \le C(1+s^\beta K_\Omega)
       \bigl(|a|+s^\beta[DG]_{C^\beta(B_{2s})}\bigr).
\]
As $s\le1$, we absorb $1+s^\beta K_\Omega$ into $C_G$, which
depends only on $n,N,p,\beta,r_*,K_\Omega$.

In normalized coordinates with $K_\Omega\le1$, the radius $R$ in the proof of
Theorem~\ref{gradient-proposition} can be chosen in terms of $n,N,p,\beta$ alone,
and hence so can $C_G$.

\section{Affine half-space Liouville theorems}\label{sec:liouville}
Let $H=\mathbb R^n_+=\{x_n>0\}$. After subtracting $c$, we may assume that
\begin{equation}\label{liou:second-derivative-assumptions}
 \operatorname{div}(|DU|^{p-2}DU)=0\quad\text{in }H,\qquad
 U(x',0)=ax',\qquad M=\|DU\|_{L^\infty(H)}<\infty.
\end{equation}
We may take $M>0$. The $M$-Lipschitz representative of $U$ extends
to $\overline H$. Integrating in $x_n$ gives
\begin{equation}\label{liou:affine-remainder-bound}
 U(x)-ax'=\int_0^{x_n}\partial_nU(x',t)\,dt,\qquad
 |U(x)-ax'|\leq Mx_n,\qquad |D(U-ax')|\leq 2M.
\end{equation}
For the last bound, note that $U(\cdot,t)\to ax'$ locally uniformly
as $t\downarrow0$. Weak-star compactness of the tangential derivatives
then gives $|a|\leq M$. Since $|DU|^{p-1}\leq M^{p-1}$, we may test the weak equation
with $W^{1,2}_0$ functions on bounded half-balls.

\subsection{Tangential differences}
For any tangential translation $h=(h',0)$, set
\[
 U_h(x)=U(x+h),\qquad w_h=U_h-U-ah',\qquad
 w_h|_{\partial H}=0,\qquad
 |w_h|\leq2M|h|,\qquad Dw_h=DU_h-DU .
\]

For $1<p<2$, testing the difference of the two equations with
$\eta^2w_h$ leaves the singular weight $(|DU_h|+|DU|)^{p-2}$
in the cutoff term. We avoid this weight by writing
$|DU_h|^{p-2}DU_h-|DU|^{p-2}DU$ as the divergence of a bounded
antisymmetric tensor.

\begin{lm}[Tangential differences]\label{liou:tangential-differences}
Let $1<p<\infty$ and suppose $U$ satisfies \eqref{liou:second-derivative-assumptions}.
Set $m=\max\{2,p\}$. Then for any tangential shift $h=(h',0)$ and any compactly supported
Lipschitz cutoff $\eta$ on $\overline H$,
\begin{equation}\label{liou:tangential-difference-estimate}
 \int_H\eta^2|Dw_h|^m\,dx
 \le C_p M^m |h|^2\int_H|D\eta|^2\,dx .
\end{equation}
\end{lm}

\begin{proof}
For $p>2$, testing with $\eta^2w_h$ gives
\[
 \begin{aligned}
 &\int_H\eta^2 (|DU_h|^{p-2}DU_h-|DU|^{p-2}DU):Dw_h\,dx\\
 &\qquad=-2\int_H\eta (|DU_h|^{p-2}DU_h-|DU|^{p-2}DU):
                (w_h\otimes D\eta)\,dx .
 \end{aligned}
\]
By \eqref{en:shifted-monotonicity} and Young's inequality,
\[
 \begin{aligned}
 \int_H\eta^2|Dw_h|^p\,dx
 &\le\int_H\eta^2 (|DU_h|+|DU|)^{p-2}|Dw_h|^2\,dx\\
 &\le C_p\int_H (|DU_h|+|DU|)^{p-2}|w_h|^2|D\eta|^2\,dx\\
 &\le C_p M^p|h|^2\int_H |D\eta|^2\,dx .
 \end{aligned}
\]

For $1<p\le2$, set
\begin{equation}\label{liou:antisymmetric-potential}
 \begin{aligned}
 \mathcal B_{ij}^{\nu}(x)
 &=\int_0^1 |DU(x+th)|^{p-2}
             (h_j\partial_iU^\nu-h_i\partial_jU^\nu)(x+th)\,dt,\\
 \mathcal B_{ij}^{\nu}&=-\mathcal B_{ji}^{\nu},\qquad
 |\mathcal B|\leq\sqrt{2}\,M^{p-1}|h|,\\
 \sum_j\partial_j\mathcal B_{ij}^{\nu}
 &=|DU_h|^{p-2}\partial_iU_h^\nu-|DU|^{p-2}\partial_iU^\nu .
 \end{aligned}
\end{equation}
For the last identity, \eqref{liou:second-derivative-assumptions}
and tangential translation give, in $\mathcal D'(H)$,
\[
 \begin{aligned}
 &\sum_j\partial_j\!\left[
  |DU|^{p-2}(h_j\partial_iU^\nu-h_i\partial_jU^\nu)\right](x+th)\\
 &\qquad=(h\cdot\nabla)(|DU|^{p-2}\partial_iU^\nu)(x+th)
 =\frac{d}{dt}\bigl[(|DU|^{p-2}\partial_iU^\nu)(x+th)\bigr].
 \end{aligned}
\]
Integrating from $t=0$ to $t=1$ gives the last identity in
\eqref{liou:antisymmetric-potential}. We also have
\[
 \sum_{i,j}\partial_i\partial_j(\eta^2\mathcal B^\nu_{ij})=0,
 \qquad \sum_j\partial_j(\eta^2\mathcal B^\nu_{ij})\in L^2(H).
\]
The first assertion follows from antisymmetry. The second follows from
the product rule, \eqref{liou:antisymmetric-potential} and the compact
support of $\eta$.
Choose $\chi\in C_c^\infty(\mathbb R^n)$ equal to one near
$\operatorname{supp}\eta$. Testing with $\chi w_h^\nu\in W^{1,2}_0(H)$
by density and summing in $\nu$ yields
\[
 \int_H\eta^2(|DU_h|^{p-2}DU_h-|DU|^{p-2}DU):Dw_h\,dx
 =-2\sum_{\nu,i,j}\int_H
     \eta\,\partial_iw_h^\nu\,\partial_j\eta\,\mathcal B_{ij}^\nu\,dx .
\]
Since $|DU_h|+|DU|\leq2M$ and $p\leq2$,
\eqref{en:shifted-monotonicity} and Cauchy--Schwarz give
\[
 c_p M^{p-2}\|\eta Dw_h\|_{L^2(H)}^2
 \leq C M^{p-1}|h|\,\|\eta Dw_h\|_{L^2(H)}\|D\eta\|_{L^2(H)}.
\]
This proves \eqref{liou:tangential-difference-estimate}.
\end{proof}

\subsection{Planar rigidity}
\begin{proof}[Proof of Theorem~\ref{liouville} in dimension two]
Fix $R>0$ and a tangential shift $h e_1$, $h\in\mathbb R$.
For $S>R$, take the logarithmic cutoff
\begin{equation}\label{eq:liouville-cutoff}
 \zeta_{R,S}(x)=
 \begin{cases}
  1,& |x|\leq R,\\
  \dfrac{\log(S/|x|)}{\log(S/R)},& R<|x|<S,\\
  0,& |x|\geq S,
 \end{cases}
 \qquad
 \int_H|D\zeta_{R,S}|^2\,dx=\frac{\pi}{\log(S/R)} .
\end{equation}
By Lemma~\ref{liou:tangential-differences} with $m=\max\{2,p\}$,
\[
 \int_{B_R^+}|Dw_h|^m\,dx
 \le \frac{C_p M^m|h|^2}{\log(S/R)}\longrightarrow0
 \qquad(S\to\infty).
\]
Thus $Dw_h=0$ in $H$ and $w_h|_{\partial H}=0$, so $w_h=0$.
It follows that $U(x_1+h,x_2)-U(x_1,x_2)=ah$ for every $h$.
Writing $U(x)=ax_1+f(x_2)$ in the weak equation gives
\begin{equation}\label{eq:liouville-ode}
 f(0)=0,\qquad
 \frac{d}{dx_2}\bigl[(|a|^2+|f'|^2)^{(p-2)/2}f'\bigr]=0 .
\end{equation}
The map $z\mapsto (|a|^2+|z|^2)^{(p-2)/2}z$ is strictly monotone
by \eqref{en:shifted-monotonicity} applied to $(a\mid z)$ and $(a\mid w)$.
Thus $f'=b$ almost everywhere. Restoring $c$ gives $U(x)=ax_1+bx_2+c$.
\end{proof}

\subsection{\texorpdfstring{$W^{2,2}$}{W\string^(2,2)} regularity up to the boundary}
To apply the weighted Hessian estimate in higher dimensions, we
need square integrability of $D^2U$ up to the plane.
By convexity, $U$ is a local minimizer of the $p$-energy. The interior
estimates in Acerbi and Fusco~\cite[Remark~2.14, p.~130]{AcerbiFusco}
for $1<p<2$ and in Mi\'skiewicz~\cite{Miskiewicz}
for $2\leq p<3$ with zero right-hand side give
\[
 U\in W^{2,2}_{\mathrm{loc}}(H;\mathbb R^N)
 \qquad (1<p<3).
\]

We integrate by parts above the plane $x_n=t$. The boundary term
is the negative derivative of the tangential energy on this plane.
It therefore suffices to find a sequence of heights tending to zero
along which this energy tends to zero.

\begin{prop}[$W^{2,2}$ regularity and the normalized equation]
\label{liou:second-derivatives}
Let $n\geq2$, $N\geq1$, and $1<p<3$. Suppose $U$ satisfies
\eqref{liou:second-derivative-assumptions}. Then for any $R>0$,
\begin{equation}\label{liou:boundary-hessian-bound}
 U\in W^{2,2}(B_R^+;\mathbb R^N),\qquad
 \int_{B_R^+}|D^2U|^2\,dx\leq C_{n,p} M^2 R^{n-2}.
\end{equation}
Moreover,
\begin{equation}\label{liou:normalized-equation}
 \Delta U+\frac{p-2}{|DU|^2}DU\,\nabla\!\left(\frac{|DU|^2}{2}\right)=0
 \quad\text{a.e. on }\{|DU|>0\},
\end{equation}
and $D^2U=0$ almost everywhere on $\{DU=0\}$. In particular,
\begin{equation}\label{liou:normalized-bound}
 |\Delta U|\leq |p-2|\,|D^2U|\qquad\text{almost everywhere in }H.
\end{equation}
\end{prop}

\begin{proof}
By \eqref{interior-estimate}, $\{|DU|>0\}$ is open. On compact subsets
of this set, the Sobolev chain rule gives
\[
 0=\operatorname{div}(|DU|^{p-2}DU)
 =|DU|^{p-2}\Delta U+(p-2)|DU|^{p-4}DU\,\nabla(|DU|^2/2)
 \quad\text{a.e.}
\]
Since the weak gradient of a Sobolev function vanishes almost everywhere
on each of its level sets, $D^2U=0$ almost everywhere on $\{DU=0\}$.
Thus
\eqref{liou:normalized-equation} and
$|\nabla(|DU|^2/2)|\le |DU|\,|D^2U|$ give \eqref{liou:normalized-bound}.

We next estimate the tangential energy near the boundary. By scaling, it suffices to take $R=1$.
Fix $0\leq\eta\leq1$ in $C_c^\infty(B_{3/2})$ with $\eta=1$ on $B_1$ and set
\[
 v=\eta(U-ax'),\qquad
 \mathcal E(t)=\int_{\mathbb R^{n-1}}|D_{x'}v(x',t)|^2\,dx'.
\]
For $h=(h',0)$, write $\tau_h f=f(\cdot+h)-f$ and $m=\max\{2,p\}$.
Lemma~\ref{liou:tangential-differences}, with a cutoff supported in $B_2$
and equal to one on $B_{3/2}$, gives
\begin{equation}\label{liou:tangential-translation-bound}
 \int_{B_{3/2}^+}|\tau_h DU|^m\,dx\leq C_{n,p}M^m|h|^2.
\end{equation}
By the product rule and \eqref{liou:affine-remainder-bound}, for $|h|<1/4$,
\[
 \begin{aligned}
 |v|&\le Mx_n,\\
 |\tau_h D_{x'}v|&\le \eta|\tau_h DU|+CM|h|\mathbf 1_{B_2^+},\\
 \|\tau_h D_{x'}v\|_{L^m(H)}^m
 &\le C_{n,p}M^m(|h|^2+|h|^m)\le C_{n,p}M^m|h|^2 .
 \end{aligned}
\]
For $i<n$ and $0<s<1/4$, Jensen's inequality yields
\[
 \left\|\partial_i v-\frac{\tau_{s e_i}v}{s}\right\|_{L^m(H)}^m
 \le \frac1s\int_0^s\|\tau_{\ell e_i}\partial_i v\|_{L^m(H)}^m\,d\ell
 \le C_{n,p}M^m s^2.
\]
Since $|\tau_{s e_i}v|\le 2Mt\,\mathbf1_{B_2^+}$ for $0<x_n<t$,
\[
 \frac1t\int_{0<x_n<t}|D_{x'}v|^m\,dx
 \leq C_{n,p}M^m
       \left(\frac{s^2}{t}+\left(\frac{t}{s}\right)^m\right)
 \longrightarrow0
 \qquad\text{for }s=t^{2/3},\quad t\downarrow0.
\]
As $m\ge2$, H\"older's inequality gives
\[
 \frac1t\int_0^t \mathcal E(\tau)\,d\tau
 \le C_n\left(\frac1t\int_{0<x_n<t}|D_{x'}v|^m\,dx\right)^{2/m}
 \longrightarrow0 .
\]
Choose $t_j\downarrow0$ with $\mathcal E(t_j)\to0$.

For each $t_0>0$, $v\in W^{2,2}(\{x_n>t_0\})$. Thus $\mathcal E$
is locally absolutely continuous on $(0,\infty)$, and for a.e. $t>0$,
\[
 \mathcal E'(t)
 =2\int_{\mathbb R^{n-1}}D_{x'}v:D_{x'}\partial_n v\,dx'
 =-2\int_{\mathbb R^{n-1}}\partial_n v\cdot\Delta_{x'}v\,dx'.
\]
Integration by parts first in $x'$ and then in $x_n$ gives
\begin{equation}\label{liou:slice-hessian}
 \begin{aligned}
 \int_{x_n>t}\bigl(|D^2v|^2-|\Delta v|^2\bigr)\,dx
 &=2\int_{x_n>t}\bigl(|D_{x'}\partial_n v|^2
                      -\partial_{nn}v\cdot\Delta_{x'}v\bigr)\,dx\\
 &=2\int_{\mathbb R^{n-1}}\partial_n v(x',t)\cdot\Delta_{x'}v(x',t)\,dx'\\
 &=-\mathcal E'(t).
 \end{aligned}
\end{equation}
The identities follow for a.e. $t>t_0$ by smooth approximation on
$\{x_n>t_0\}$ and Fubini's theorem. By \eqref{liou:normalized-bound},
\[
 |\Delta v|\le |p-2|\,|D^2v|+C_{n,p}M\mathbf 1_{B_{3/2}^+},
 \qquad c_p=\tfrac12(1-|p-2|^2)>0 .
\]
Hence Young's inequality and \eqref{liou:slice-hessian} give
\[
 c_p\int_{x_n>t}|D^2v|^2\,dx\leq C_{n,p}M^2-\mathcal E'(t).
\]
For $0<t_j<t$,
\[
 \begin{aligned}
 c_p(t-t_j)\int_{x_n>t}|D^2v|^2\,dx
 &\le c_p\int_{t_j}^t\int_{x_n>\tau}|D^2v|^2\,dx\,d\tau\\
 &\le C_{n,p}M^2(t-t_j)+\mathcal E(t_j)-\mathcal E(t).
 \end{aligned}
\]
Letting $j\to\infty$ and then $t\downarrow0$ gives
$\int_{B_1^+}|D^2U|^2\,dx\le \int_H|D^2v|^2\,dx\le C_{n,p}M^2$.
\end{proof}

\subsection{Higher-dimensional rigidity}\label{pre:hessian}
The constant in the following weighted estimate determines the range
of $p$ in Theorem~\ref{liouville} for $n\ge3$.

\begin{lm}[Weighted Hessian estimate]\label{liou:weighted-lemma}
Let $n\ge3$ and let $w\in W^{2,2}(H;\mathbb R^N)$ have zero trace on
$\partial H$ and support in $\{r_0\le |x|\le r_1\}$,
$0<r_0<r_1<\infty$. Then
\begin{equation}\label{pre:weighted-hessian}
 c_n\int_H |x|^{2-n}|D^2w|^2\,dx
 \le\int_H |x|^{2-n}|\Delta w|^2\,dx,\qquad c_n=\frac{n+1}{2n-1}.
\end{equation}
\end{lm}

\begin{proof}
For $\varphi\in C_c^\infty(B_1\setminus\{0\})$ and $0<\gamma<1$,
the terms at the origin and on $\partial B_1$ in Koshelev's estimate
\cite[Lemma~2.5, (2.19)--(2.20)]{Koshelev1995} vanish. Thus
\begin{equation}\label{pre:koshelev}
 \begin{aligned}
 \int_{B_1}|x|^{2-n-2\gamma}|D^2\varphi|^2\,dx
 &\le C_{n,\gamma}\int_{B_1}|x|^{2-n-2\gamma}|\Delta\varphi|^2\,dx,\\
 C_{n,\gamma}
 &=1+\frac{(n-2+2\gamma)
       \bigl((1+\gamma)^2+[2-(1-\gamma)^2]n\bigr)}
       {(n+1+\gamma)^2(1-\gamma)^2}.
 \end{aligned}
\end{equation}
Letting $\gamma\downarrow0$ on the fixed support of $\varphi$ gives
\[
 \lim_{\gamma\downarrow0}C_{n,\gamma}
 =1+\frac{n-2}{n+1}=\frac{2n-1}{n+1}=c_n^{-1}.
\]

\Needspace{8\baselineskip}
\noindent By scaling,
\[
 c_n\int_{\mathbb R^n}|x|^{2-n}|D^2\varphi|^2\,dx
 \le\int_{\mathbb R^n}|x|^{2-n}|\Delta\varphi|^2\,dx
 \quad\bigl(\varphi\in C_c^\infty(\mathbb R^n\setminus\{0\})\bigr).
\]
For the odd extension $\widehat w$ of $w$, the tangential derivatives
have zero trace and the normal derivatives have matching traces on the
two sides of $\partial H$. Integration by parts on the two half-spaces
therefore gives $\widehat w\in W^{2,2}(\mathbb R^n)$.
Mollify $\widehat w$ with a radial kernel,
apply the last estimate componentwise and pass to the limit on
$\{r_0/2\le |x|\le 2r_1\}$. The two half-spaces contribute equally,
which proves \eqref{pre:weighted-hessian}.
\end{proof}

\begin{proof}[Proof of Theorem~\ref{liouville} in higher dimensions]
Assume $n\ge3$ and $|p-2|<\sqrt{c_n}<1$. For $v=U-ax'$,
\eqref{liou:affine-remainder-bound} and
Proposition~\ref{liou:second-derivatives} give
\begin{equation}\label{liou:weighted-preparation}
 v|_{\partial H}=0,\qquad |v|\leq Mx_n,\qquad |Dv|\leq2M,\qquad
 |\Delta v|\leq|p-2||D^2v|,\qquad v\in W^{2,2}(B_R^+)
 \quad(R<\infty).
\end{equation}
Choose $\chi\in C_c^\infty((-2,2))$ with $0\leq\chi\leq1$ and
$\chi=1$ on $[-1,1]$. For $T\geq1$ let
\begin{equation}\label{liou:logarithmic-cutoff}
 \begin{gathered}
 \eta_T(x)=\chi\!\left(\frac{\log|x|}{T}\right),\qquad w_T=\eta_Tv,\\
 \operatorname{supp}\eta_T\subset\{e^{-2T}\leq |x|\leq e^{2T}\},
 \qquad \eta_T=1\text{ on }\{e^{-T}\leq |x|\leq e^T\},\\
 |D\eta_T|\leq\frac{C}{T|x|},\qquad
 |D^2\eta_T|\leq\frac{C_n}{T|x|^2}.
 \end{gathered}
\end{equation}
Thus $w_T\in W^{2,2}(H)$ has zero trace and support in
$\{e^{-2T}\le |x|\le e^{2T}\}$.

By the product rule,
\[
 |D^2w_T-\eta_TD^2v|+|\Delta w_T-\eta_T\Delta v|
 \leq C_n\bigl(|D\eta_T||Dv|+|D^2\eta_T||v|\bigr)
 \leq \frac{C_nM}{T|x|}.
\]
Integrating in polar coordinates gives
\begin{equation}\label{liou:cutoff-error-bound}
 \begin{aligned}
 &\left(\int_H |x|^{2-n}|D^2w_T-\eta_TD^2v|^2\,dx\right)^{1/2}
 +\left(\int_H |x|^{2-n}|\Delta w_T-\eta_T\Delta v|^2\,dx\right)^{1/2}\\
 &\qquad\leq \frac{C_nM}{T}
 \left(\int_{e^{-2T}}^{e^{2T}}\frac{dr}{r}\right)^{1/2}
 \leq \frac{C_nM}{\sqrt T}.
 \end{aligned}
\end{equation}
Applying \eqref{pre:weighted-hessian} to $w_T$ and using
\eqref{liou:weighted-preparation} and \eqref{liou:cutoff-error-bound}, we obtain
\begin{equation}\label{liou:weighted-absorption}
 \begin{aligned}
 \sqrt{c_n}\left(\int_H |x|^{2-n}|D^2w_T|^2\,dx\right)^{1/2}
 &\leq \left(\int_H |x|^{2-n}|\Delta w_T|^2\,dx\right)^{1/2}\\
 &\leq \left(\int_H |x|^{2-n}|\eta_T\Delta v|^2\,dx\right)^{1/2}
       +\frac{C_nM}{\sqrt T}\\
 &\leq |p-2|\left(\int_H |x|^{2-n}|\eta_TD^2v|^2\,dx\right)^{1/2}
       +\frac{C_nM}{\sqrt T}\\
 &\leq |p-2|\left(\int_H |x|^{2-n}|D^2w_T|^2\,dx\right)^{1/2}
       +\frac{C_nM}{\sqrt T}.
 \end{aligned}
\end{equation}
Thus
\[
 (\sqrt{c_n}-|p-2|)
 \left(\int_H |x|^{2-n}|D^2w_T|^2\,dx\right)^{1/2}
 \leq \frac{C_nM}{\sqrt T}.
\]

For $0<r_0<r_1$ and all sufficiently large $T$,
$D^2w_T=D^2U$ on $H\cap\{r_0<|x|<r_1\}$. Since $\sqrt{c_n}>|p-2|$,
\begin{equation}\label{liou:weighted-vanishing}
 \int_{H\cap\{r_0<|x|<r_1\}}|x|^{2-n}|D^2U|^2\,dx
 \leq\int_H |x|^{2-n}|D^2w_T|^2\,dx
 \leq\frac{C_nM^2}{(\sqrt{c_n}-|p-2|)^2 T}
 \longrightarrow0 .
\end{equation}
Thus $D^2U=0$ in $H$. Adding back $c$ gives $U(x)=ax'+bx_n+c$.
\end{proof}

\section{Boundary \texorpdfstring{$C^{1,\alpha}$}{C¹,α} regularity}\label{reg:section}
Throughout this section we assume $n\geq2$, $N\geq1$, $1<p<\infty$,
$0<\beta<1$, and \eqref{rigidity-n}.
Let $0<\sigma\le1$ be any exponent for which the interior gradient
estimate \eqref{interior-input} holds with constant $C_\sigma$. Fix
\[
 0<\alpha\le\beta,\qquad \alpha<\sigma .
\]
The strict inequality $\alpha<\sigma$ is used only in the proof
of Lemma~\ref{reg:small-slope} to choose the radius $\rho$.

\Needspace{6\baselineskip}
We use \eqref{rigidity-n} only in Lemma~\ref{reg:flat-compactness}.
By compactness, $Du$ is close in mean square to a matrix $Q=(a\mid b)$
at a smaller scale, with $a$ prescribed by the boundary data.
Following Wang's interior argument \cite[Section~4]{Wang}, we iterate
the gradient bound as long as $|Q|\le\kappa$. At the first scale
with $|Q|>\kappa$, Corollary~\ref{en:decay} gives decay at all smaller
scales.

We assume that the boundary is locally of class $C^{1,\beta}$
and that the Dirichlet data are continuous.
The following lemma requires no uniform bound on the
$C^{1,\beta}$ norms of the functions defining the boundary.

\begin{lm}[Perturbation of the Liouville theorem]\label{reg:flat-compactness}
For any $\varepsilon>0$, there exists $R>1$, depending only on
$n,N,p$ and $\varepsilon$, such that if $u$ solves \eqref{local-problem}
in $\Omega_R$ with $u=g$ on $\Gamma_R$ and
\begin{equation}\label{reg:compactness-hypotheses}
 \begin{gathered}
 \|Du\|_{L^\infty(\Omega_R)}\leq1,\qquad |a|\leq\sqrt{n-1},\qquad
 \|g-ax'\|_{L^\infty(\Gamma_R)}\leq R^{-1},\\
 B_R\cap\{x_n>R^{-1}\}\subset\Omega_R
 \subset B_R\cap\{x_n>-R^{-1}\},
 \end{gathered}
\end{equation}
then there is $b\in\mathbb R^N$ such that $Q=(a\mid b)$ satisfies
\begin{equation}\label{reg:large-ball-approximation}
 \|u-Qx\|_{L^\infty(\Omega_1)}
 +\left(\fint_{\Omega_1}|Du-Q|^2\right)^{1/2}
 \leq\varepsilon.
\end{equation}
Moreover, $|b|\leq1$.
\end{lm}

\begin{proof}
Suppose the conclusion fails for some $\varepsilon_0>0$.
For $R_j=j+1$, choose weak solutions $u_j$ of \eqref{local-problem} in
$\Omega_{j,R_j}$ with trace $g_j$ and matrices $a_j$ such that
\[
 \begin{gathered}
 \|Du_j\|_{L^\infty(\Omega_{j,R_j})}\le1,\quad
 |a_j|\le\sqrt{n-1},\quad
 \|g_j-a_jx'\|_{L^\infty(\Gamma_{j,R_j})}\le R_j^{-1},\\
 B_{R_j}\cap\{x_n>R_j^{-1}\}\subset\Omega_{j,R_j}
 \subset B_{R_j}\cap\{x_n>-R_j^{-1}\},
 \end{gathered}
\]
but
\[
 \|u_j-Qx\|_{L^\infty(\Omega_{j,1})}
 +\left(\fint_{\Omega_{j,1}}|Du_j-Q|^2\,dx\right)^{1/2}>\varepsilon_0
\]
for every $Q=(a_j\mid b)$ with $b\in\mathbb R^N$ and $|b|\le1$.

Passing to a subsequence, we may assume that $a_j\to a$.
Fix $m\ge1$. For $j$ sufficiently large and $x\in\Omega_{j,m}$, let
$z_j=(x',s_j)$ be the first boundary point on the vertical segment
from $x$ in the direction $-e_n$. Then
\[
 |s_j|\le R_j^{-1},\qquad z_j\in B_{m+1}\subset B_{R_j},\qquad
 |g_j(z_j)-a_jx'|\le R_j^{-1}.
\]
Since $\partial\Omega_j$ is locally Lipschitz near $z_j$,
the gradient bound implies that $u_j$ has a continuous
representative up to the boundary near $z_j$ and agrees
with $g_j$ there. Hence
\begin{equation}\label{reg:normal-bound}
 |u_j(x)-a_jx'|
 \le |u_j(x)-g_j(z_j)|+|g_j(z_j)-a_jx'|
 \le x_n-s_j+R_j^{-1}\le |x_n|+2R_j^{-1}.
\end{equation}
By \eqref{reg:normal-bound}, the interior estimate \eqref{interior-input}
and a diagonal argument, we may assume that
\[
 u_j\longrightarrow U,\qquad Du_j\longrightarrow DU
 \quad\text{locally uniformly in }\mathbb R^n_+.
\]
Passing to the limit in the equation and in \eqref{reg:normal-bound}, we obtain
\[
 \operatorname{div}(|DU|^{p-2}DU)=0\quad\text{in }\mathbb R^n_+,\qquad
 |DU|\le1,\qquad |U(x)-ax'|\le x_n.
\]
In particular, $U(x',0)=ax'$. By \eqref{rigidity-n},
\[
 U(x)=ax'+bx_n\qquad\text{for some }b\in\mathbb R^N,\quad |b|\le1.
\]
Let $Q_j=(a_j\mid b)$ and fix $0<d<1$.
On $\overline B_1\cap\{x_n\ge d\}$ we have
$u_j-Q_jx\to0$ and $Du_j-Q_j\to0$ uniformly.
On $\Omega_{j,1}\cap\{x_n<d\}$, for $R_j^{-1}<d$, \eqref{reg:normal-bound} gives
\[
 |u_j-Q_jx|\le 2d+2R_j^{-1},\qquad |Du_j-Q_j|\le1+\sqrt n.
\]
Since $|\Omega_{j,1}\cap\{x_n<d\}|\le Cd$ and
$|\Omega_{j,1}|\to|B_1^+|$, we have
\[
 \limsup_{j\to\infty}\|u_j-Q_jx\|_{L^\infty(\Omega_{j,1})}\le 2d,\qquad
 \limsup_{j\to\infty}\fint_{\Omega_{j,1}}|Du_j-Q_j|^2\,dx\le Cd.
\]
Letting $d\downarrow0$, we obtain a contradiction.
\end{proof}

In what follows, we work in the normalized coordinates of
Section~\ref{pre:boundary-geometry} with $g(0)=0$ and write
$D_\Gamma g(0)=(a\mid0)$.
Rescaling Lemma~\ref{reg:flat-compactness}, we find a matrix $Q=(a\mid b)$
such that $Du$ is close to $Q$ in mean square on $\Omega_\lambda$.
The radius $\lambda$ depends on the prescribed accuracy $\varepsilon$.
The matrix $Q$ itself need not be small, as is seen by taking
$u(x)=bx_n$ with $|b|=1$ in $B_1^+$.

\Needspace{10\baselineskip}
\begin{crl}[Affine approximation]\label{reg:affine}
Fix $0<\varepsilon<1$. There exist $0<\lambda,~\delta<1$,
depending only on $n,N,p$ and $\varepsilon$, such that if $u$ solves
\eqref{local-problem} in $\Omega_1$ with $u=g$ on $\Gamma_1$ and
\begin{equation}\label{reg:key-normalization}
 \|Du\|_{L^\infty(\Omega_1)}\leq1,\qquad
 \|g-ax'\|_{L^\infty(\Gamma_1)}\leq\delta,\qquad K_\Omega\leq\delta,
\end{equation}
then there exists $b$ such that $Q=(a\mid b)$ satisfies
\begin{equation}\label{reg:affine-estimate}
 \begin{gathered}
 |b|\leq1,\qquad |a|\leq\sqrt{n-1},\qquad |Q|\leq\sqrt n,\\
 \text{and}~~\left(\fint_{\Omega_\lambda}|Du-Q|^2\right)^{1/2}
 \leq\varepsilon.
 \end{gathered}
\end{equation}
\end{crl}

\begin{proof}
For $|\xi|=1$, take a unit-speed $C^1$ boundary curve $\gamma$ with
$\gamma(0)=0$ and $\gamma'(0)=(\xi,0)$. Integrate along $\gamma+h e_n$ in $\Omega_1$ and let $h\downarrow0$.
Since $u=g$ on $\Gamma_1$,
\[
 |g(\gamma(s))-g(0)|\le s\|Du\|_{L^\infty(\Omega_1)}\le s
 \quad\Longrightarrow\quad |a\xi|\le1
\]
for small $s>0$. Hence $|a|\le\sqrt{n-1}$.

Let $1/\lambda$ be the radius given by Lemma~\ref{reg:flat-compactness}
and take $0<\delta\le\lambda^2$. For $v(y)=u(\lambda y)/\lambda$ in
$\lambda^{-1}\Omega_1$, we have $|Dv|\le1$. Since $K_\Omega\le\delta\le\lambda^2$,
\eqref{pre:boundary-flatness} and the bound on $g-ax'$ give
\[
 \begin{gathered}
 B_{1/\lambda}\cap\{y_n>\lambda\}\subset\lambda^{-1}\Omega_1
 \subset B_{1/\lambda}\cap\{y_n>-\lambda\},\\
 \displaystyle
 \sup_{y\in\lambda^{-1}\Gamma_1}
 |g(\lambda y)/\lambda-ay'|\le\delta/\lambda\le\lambda.
 \end{gathered}
\]
Apply Lemma~\ref{reg:flat-compactness} to $v$ and scale back to obtain
\eqref{reg:affine-estimate}.
\end{proof}

The next lemma assumes that $Du$ is close to $Q$ in mean square on
$\Omega_\lambda$ for some $0<\lambda\leq1$. If $|Q|$ is also small,
the stronger assumption on the boundary data below allows us to reduce
the gradient bound from $1$ to $\rho^\alpha$ on $\Omega_\rho$.
The key point is that $\rho$ is independent of $\lambda$.
In Proposition~\ref{reg:boundary-decay} we fix $\rho$ before choosing
$\lambda$ in Corollary~\ref{reg:affine}. Even when $\lambda<\rho$,
the gradient bound improves on all of $\Omega_\rho$.

Passing to a subsequence, we may assume that the comparison maps $h_j$
satisfy $D_n h_j(0)\to b$. We show that $b=0$ even if $\lambda_j\to0$.

\begin{lm}[Gradient reduction for small slopes]\label{reg:small-slope}
There exist $0<\rho,\kappa<1$ and $0<\delta_1<1$, depending only on
$n,N,p,\beta,\alpha,\sigma,C_\sigma$, such that if $u$ solves \eqref{local-problem} in
$\Omega_1$ with $u=g$ on $\Gamma_1$,
\[
 \|Du\|_{L^\infty(\Omega_1)}\leq1,\qquad
 [g-ax']_{C^{1,\beta}(\Gamma_1)}+K_\Omega\leq\delta_1,
\]
and for some $0<\lambda\leq1$ and a matrix $Q=(a\mid b)$ with $|Q|\leq\kappa$ satisfies
\[
 \left(\fint_{\Omega_\lambda}|Du-Q|^2\right)^{1/2}\leq\kappa,
\]
then
\begin{equation}\label{reg:reduction}
 \|Du\|_{L^\infty(\Omega_\rho)}\leq\rho^\alpha.
\end{equation}
\end{lm}

\begin{proof}
Since $\alpha<\sigma$, choose $\rho\in(0,1/8)$ so that
\[
 C_*\rho^\sigma<\rho^\alpha,
\]
where $C_*=C_*(n,N,p,\beta,\sigma,C_\sigma)$ is the constant in the
last estimate below, independent of $\rho$.

We argue by contradiction. If not, then there would exist
$\{\Omega_j\}_{j=1}^\infty$, $\{u_j\}_{j=1}^\infty$,
$\{\lambda_j\}_{j=1}^\infty$ and $\{Q_j\}_{j=1}^\infty$ such that
$u_j\in W^{1,p}(\Omega_{j,1};\mathbb R^N)$ is a weak solution of
\[
 \begin{cases}
 \operatorname{div}(|Du_j|^{p-2}Du_j)=0 & \text{in }\Omega_{j,1},\\
 u_j=g_j & \text{on }\Gamma_{j,1},
 \end{cases}
\]
with
\[
 \begin{gathered}
 \|Du_j\|_{L^\infty(\Omega_{j,1})}\leq1,\qquad
 [g_j-a_jx']_{C^{1,\beta}(\Gamma_{j,1})}+K_{\Omega_j}\leq j^{-1},\\
 0<\lambda_j\leq1,\qquad Q_j=(a_j\mid b_j),\qquad |Q_j|\leq j^{-1},\\
 \left(\fint_{\Omega_{j,\lambda_j}}|Du_j-Q_j|^2\right)^{1/2}\leq j^{-1}.
 \end{gathered}
\]
But we have
\[
 \|Du_j\|_{L^\infty(\Omega_{j,\rho})}>\rho^\alpha.
\]

Since $g_j(0)=0$ and $D_\Gamma g_j(0)=(a_j\mid0)$, \eqref{geometry}
and \eqref{pre:geometry-scaling} give, for $0<s\leq1$,
\[
 \|2g_j(s\,\cdot/2)/s\|_{C^{1,\beta}(\partial(2s^{-1}\Omega_j)\cap B_2)}
 \leq C\bigl(|a_j|+s^\beta[g_j-a_jx']_{C^{1,\beta}(\Gamma_{j,1})}\bigr)
 \leq C/j.
\]
Applying Theorem~\ref{gradient-proposition} to $2u_j(s\,\cdot/2)/s$, we obtain
\[
 \|Du_j\|_{L^\infty(\Omega_{j,s/2})}
 \leq C\left[\left(\fint_{\Omega_{j,s}}|Du_j|^p\right)^{1/p}+j^{-1}\right].
\]
Since $|Du_j|\leq1$, we have
\[
 \left(\fint_{\Omega_{j,\lambda_j}}|Du_j|^p\right)^{1/p}
 \leq\left(\fint_{\Omega_{j,\lambda_j}}|Du_j|^2\right)^{\min\{1/2,1/p\}}
 \leq (2/j)^{\min\{1,2/p\}}.
\]
Taking $s=\lambda_j$ in the gradient bound above, we obtain
\[
 \|Du_j\|_{L^\infty(\Omega_{j,\lambda_j/2})}\longrightarrow0.
\]

Since $[g_j]_{\operatorname{Lip}(\Gamma_{j,1})}+K_{\Omega_j}\to0$,
for each $k\geq1$ we may apply Lemma~\ref{en:flat-comparison} with
$\tau=1/k$ to $2u_j(\cdot/2)$ for all sufficiently large $j$.
Passing to a subsequence and scaling back, we obtain $p$-harmonic maps
$h_j$ in $B_1^+$ with $h_j=0$ on $T_1$ whose odd extensions satisfy
\[
 \fint_{\Omega_{j,1/2}}|Du_j-D\widehat h_j|^p
 \longrightarrow0,\qquad
 \|D\widehat h_j\|_{C^\sigma(B_{1/2})}\leq C.
\]
We may assume that $D\widehat h_j(0)=(0\mid D_n h_j(0))\to(0\mid b)$.
Set $P_j=(a_j\mid b)$. For each fixed $0<s<1/4$, \eqref{geometry} gives
\[
 \left(\fint_{\Omega_{j,s}}|Du_j-P_j|^p\right)^{1/p}
 \leq Cs^{-n/p}
 \left(\fint_{\Omega_{j,1/2}}|Du_j-D\widehat h_j|^p\right)^{1/p}
 +Cs^\sigma+|D\widehat h_j(0)-P_j|.
\]

We claim that $b=0$. If $|b|>0$, then $|b|\leq|P_j|\leq2|b|$
for all sufficiently large $j$. Choosing first $s$ small and then $j$
large, we may apply Corollary~\ref{en:decay} with $R=s$, $Q_0=P_j$,
$a_0=|b|$ and $a_1=2|b|$. Thus there is a matrix $S_j$ such that
\[
 \tfrac12|b|\leq |S_j|\leq4|b|,\qquad
 \lim_{t\downarrow0}e_{S_j}^{u_j}(t)=0.
\]
Since $|Du_j|\leq1$, for each such $j$ we have
\[
 \fint_{\Omega_{j,t}}|Du_j-S_j|^2
 \leq C(p,|b|)\,e_{S_j}^{u_j}(t)^2\longrightarrow0
 \qquad(t\downarrow0).
\]
Hence
\[
 \frac{|b|}{2}\leq |S_j|
 =\lim_{t\downarrow0}\left(\fint_{\Omega_{j,t}}|Du_j|^2\right)^{1/2}
 \leq\|Du_j\|_{L^\infty(\Omega_{j,\lambda_j/2})}.
\]
Letting $j\to\infty$ gives a contradiction.

Thus $P_j\to0$. Taking $s=2\rho$ in the gradient bound and the
comparison estimate above, we obtain
\[
 \rho^\alpha\leq\limsup_{j\to\infty}\|Du_j\|_{L^\infty(\Omega_{j,\rho})}
 \leq C\limsup_{j\to\infty}
 \left(\fint_{\Omega_{j,2\rho}}|Du_j|^p\right)^{1/p}
 \leq C_*\rho^\sigma<\rho^\alpha,
\]
a contradiction.
\end{proof}

\begin{lm}[Excess decay at a nondegenerate slope]\label{reg:nondegenerate}
Let $u$ solve \eqref{local-problem} in $\Omega_1$ with $u=g$ on $\Gamma_1$.
Suppose $\|Du\|_{L^\infty(\Omega_1)}\leq1$ and $K_\Omega\leq1$.
For any $\kappa\in(0,1)$, there exist $\delta_0>0$ and $C>0$,
depending only on $n,N,p,\beta,\kappa$, such that if $0<r\leq1$
and a compatible matrix $Q=(a\mid b)$ satisfies
\begin{equation}\label{reg:nondegenerate-hyp}
 \kappa<|Q|\leq\sqrt n,\qquad
 \left(\fint_{\Omega_r}|Du-Q|^2\right)^{1/2}
       +r^\beta\bigl([g-ax']_{C^{1,\beta}(\Gamma_1)}+K_\Omega\bigr)\leq\delta_0,
\end{equation}
then there is a matrix $S=(a\mid b_*)$ such that
\begin{equation}\label{reg:decay}
 \left(\fint_{\Omega_s}|Du-S|^2\right)^{1/2}
 \leq C\left(\frac{s}{r}\right)^{\beta}
 \left[
   \left(\fint_{\Omega_r}|Du-Q|^2\right)^{1/2}+r^\beta\bigl([g-ax']_{C^{1,\beta}(\Gamma_1)}+K_\Omega\bigr)
 \right]
 \qquad(0<s\leq r).
\end{equation}
Moreover, $|S-Q|\leq\kappa/2$.
\end{lm}

\begin{proof}
Since $|Du-Q|\le 1+\sqrt n$, H\"older's inequality for $p\le2$ and
interpolation for $p>2$ give
\[
 \left(\fint_{\Omega_r}|Du-Q|^p\right)^{1/p}
 \le C\delta_0^{\min\{1,2/p\}}.
\]
For $\delta_0$ sufficiently small, \eqref{reg:nondegenerate-hyp}
and $\Gamma_r\subset\Gamma_1$ allow us to apply Corollary~\ref{en:decay}
with $R=r$, $Q_0=Q$, $a_0=\kappa$ and $a_1=\sqrt n$.
Set $S=Q_\infty$. For $P\in\{Q,S\}$ we have $\kappa/2\le |P|\le 2\sqrt n$.
Since $|Du|\le1$,
\[
 e_P^u(s)^2=\fint_{\Omega_s}(|P|+|Du-P|)^{p-2}|Du-P|^2
 \asymp \fint_{\Omega_s}|Du-P|^2
 \qquad (0<s\le r).
\]
Thus \eqref{en:decay-conclusion} gives \eqref{reg:decay}, and
\[
 \begin{aligned}
 |S-Q|&\le C\bigl[e_Q^u(r)+r^\beta
       \bigl([g-ax']_{C^{1,\beta}(\Gamma_r)}+K_\Omega\bigr)\bigr]\\
 &\le C\left[\left(\fint_{\Omega_r}|Du-Q|^2\right)^{1/2}
       +r^\beta\bigl([g-ax']_{C^{1,\beta}(\Gamma_1)}+K_\Omega\bigr)\right]
 \le C\delta_0\le\kappa/2
 \end{aligned}
\]
upon decreasing $\delta_0$.
\end{proof}

\Needspace{10\baselineskip}
\begin{prop}[Decay of the boundary gradient excess]\label{reg:boundary-decay}
Let $u$ solve \eqref{local-problem} in $\Omega_2$ with $u=g$ on $\Gamma_2$.
Suppose that
\[
 \|Du\|_{L^\infty(\Omega_2)}\leq1,\qquad 2^\beta K_\Omega\leq1.
\]
Then there is a matrix $S=(a\mid b_*)$ such that
\begin{equation}\label{reg:boundary-average}
 \fint_{\Omega_s}|Du-S|^2\leq Cs^{2\alpha}
 \qquad(0<s\le1).
\end{equation}
Moreover, $|S|\le C$. The constant $C$ depends only on
$n,N,p,\beta,\alpha,\sigma,C_\sigma$ and
$[g-ax']_{C^{1,\beta}(\Gamma_2)}$.
\end{prop}

\begin{proof}
Take $\rho,\kappa,\delta_1$ from Lemma~\ref{reg:small-slope}
and $\delta_0$ from Lemma~\ref{reg:nondegenerate} for this $\kappa$.
For $\varepsilon=\tfrac12\min\{\kappa,\delta_0,\delta_1\}$, take
$\lambda,\delta$ from Corollary~\ref{reg:affine} and decrease $\delta$
so that $\delta\leq\varepsilon$. Let
\begin{equation}\label{reg:parameter-selection}
 \begin{gathered}
 \mu=\rho^\alpha,\qquad
 t=\min\left\{\frac1{16},\left(\frac{\delta}{1+[g-ax']_{C^{1,\beta}(\Gamma_2)}+K_\Omega}\right)^{1/\beta}\right\}.
 \end{gathered}
\end{equation}
Set
\begin{equation}\label{reg:repeated-scaling}
 \begin{gathered}
 r_k=t\rho^k,\qquad \Omega^{(k)}=r_k^{-1}\Omega,\qquad
 \Gamma_1^{(k)}=\partial\Omega^{(k)}\cap B_1,\\
 u_k(x)=\frac{u(r_kx)}{r_k\mu^k},\qquad
 g_k(x)=\frac{g(r_kx)}{r_k\mu^k},\qquad a_k=\mu^{-k}a .
 \end{gathered}
\end{equation}
The induction starts with $\|Du\|_{L^\infty(\Omega_{r_0})}\leq1$.
If $\|Du\|_{L^\infty(\Omega_{r_k})}\leq\mu^k$, then $u_k$ solves \eqref{local-problem} on $\Omega^{(k)}\cap B_1$ with
trace $g_k$, and
\begin{equation}\label{reg:scaled-data}
 \begin{gathered}
 \|Du_k\|_{L^\infty(\Omega^{(k)}\cap B_1)}\leq1,\qquad
 K_{\Omega^{(k)}}=r_k^\beta K_\Omega,\\
 [g_k-a_kx']_{C^{1,\beta}(\Gamma_1^{(k)})}
 \leq t^\beta\rho^{k(\beta-\alpha)} [g-ax']_{C^{1,\beta}(\Gamma_2)},\\
 [g_k-a_kx']_{C^{1,\beta}(\Gamma_1^{(k)})}+K_{\Omega^{(k)}}\leq\delta .
 \end{gathered}
\end{equation}
The factor $\rho^{k(\beta-\alpha)}$ is at most one. Even when
$\alpha=\beta$, the initial choice of $t$ keeps the scaled data small
at every step.
Since $g_k(0)=0$ and $D_\Gamma g_k(0)=(a_k\mid0)$,
$\|g_k-a_kx'\|_{L^\infty(\Gamma_1^{(k)})}\leq [g_k-a_kx']_{C^{1,\beta}(\Gamma_1^{(k)})}$.
Let $Q_k=(a_k\mid b_k)$ be the slope from Corollary~\ref{reg:affine}.
If $|Q_k|\leq\kappa$, then \eqref{reg:affine-estimate} and
\eqref{reg:scaled-data} give the hypotheses of Lemma~\ref{reg:small-slope}
at the scale $\lambda$, since $\varepsilon\leq\kappa$ and $\delta\leq\delta_1$. Hence
\[
 \|Du\|_{L^\infty(\Omega_{r_{k+1}})}
 =\mu^k\|Du_k\|_{L^\infty(\Omega^{(k)}\cap B_\rho)}\leq\mu^{k+1}.
\]

If $|Q_k|\leq\kappa$ at every step, then
$|a|=\mu^k|a_k|\leq\kappa\mu^k\to0$. Set $S=0$. For
$r_{j+1}<s\leq r_j$,
\[
 \left(\fint_{\Omega_s}|Du|^2\right)^{1/2}
 \leq\mu^j\leq(s/(\rho t))^{\alpha} .
\]
Otherwise let $k=\min\{j:|Q_j|>\kappa\}$. By
\eqref{reg:affine-estimate} and \eqref{reg:scaled-data},
\[
 \left(\fint_{\Omega^{(k)}\cap B_{\lambda}}|Du_k-Q_k|^2\right)^{1/2}
 +\lambda^\beta\bigl([g_k-a_kx']_{C^{1,\beta}(\Gamma_1^{(k)})}+K_{\Omega^{(k)}}\bigr)
 \le\varepsilon+\delta\le\delta_0.
\]
Lemma~\ref{reg:nondegenerate} gives $S_k=(a_k\mid c_k)$. Then
\[
 S=\mu^k S_k=(a\mid\mu^k c_k),\qquad |S|\le2\sqrt n\,\mu^k .
\]
By \eqref{reg:decay} for $0<s\leq\lambda r_k$ and the induction bound
for $\lambda r_k<s\leq r_k$,
\[
 \left(\fint_{\Omega_s}|Du-S|^2\right)^{1/2}
 \leq \begin{cases}
 C\mu^k(s/(\lambda r_k))^{\beta}, & 0<s\leq\lambda r_k,\\
 \mu^k+|S|,& \lambda r_k<s\leq r_k
 \end{cases}
 \leq C(s/(\lambda t))^{\alpha} .
\]
For $r_k<s\leq t$, take $j<k$ with $r_{j+1}<s\leq r_j$.
Since $\|Du\|_{L^\infty(\Omega_{r_j})}\leq\mu^j$,
\[
 \left(\fint_{\Omega_s}|Du-S|^2\right)^{1/2}
 \leq\mu^j+C\mu^k\leq C(s/(\rho t))^{\alpha} .
\]
For $t<s\le1$, $|Du-S|\le 1+|S|$ and $1\le(s/t)^{\alpha}$ give
\eqref{reg:boundary-average}.
\end{proof}

\begin{proof}[Proof of Theorem~\ref{main}]
Assume \eqref{rigidity-n}, which follows from Theorem~\ref{liouville}
in the range \eqref{liouville-range}. Let
$M=\|Du\|_{L^p(\Omega_2)}+\|g\|_{C^{1,\beta}(\Gamma_2)}$.
For bounded $u$ we may use $\|u\|_{L^\infty(\Omega_2)}$ in place of
$\|Du\|_{L^p(\Omega_2)}$. Assume $M>0$. Choose
$0<s_0<\min\{r_*/8,1/16\}$ small enough in terms of the constants in \eqref{pre:boundary-flatness}.
For $z\in\Gamma_{3/2}$ we have $B_{8s_0}(z)\subset B_2$.
Theorem~\ref{gradient-proposition} on $B_2$ and $B_{4s_0}(z)$ gives
\[
 \|Du\|_{L^\infty(\Omega_1)}+\|Du\|_{L^\infty(\Omega_{2s_0}(z))}
 \le L=CM,\qquad L\ge M .
\]

For each $z\in\Gamma_{3/2}$ we claim that some $P_z$ satisfies
\begin{equation}\label{reg:all-centers}
 |P_z|\leq CM,\qquad
 \fint_{\Omega_r(z)}|Du-P_z|^2\leq CM^2r^{2\alpha}
 \qquad(0<r<s_0/8).
\end{equation}
Fix $z$ and take an orthogonal matrix $R_z$ with $R_z e_n=n_z$. Set
\begin{equation}\label{reg:restored-normalization}
 \begin{gathered}
 \Omega^z=s_0^{-1}R_z^{\mathsf T}(\Omega-z),\qquad
 (a_z\mid 0)=L^{-1}D_\Gamma g(z)R_z,\\
 v_z(y)=\frac{u(z+s_0R_zy)-g(z)}{s_0L},\qquad
 g_z(y)=\frac{g(z+s_0R_zy)-g(z)}{s_0L}.
 \end{gathered}
\end{equation}
In these coordinates,
\[
 \|Dv_z\|_{L^\infty(\Omega^z\cap B_2)}\le1,\qquad
 g_z(0)=0,\qquad D_\Gamma g_z(0)=(a_z\mid0),\qquad
 2^\beta K_{\Omega^z}=(2s_0)^\beta K_\Omega\le1 .
\]
By \eqref{geometry}, $[a_z y']_{C^{1,\beta}(\partial\Omega^z\cap B_2)}
\le C|a_z|K_{\Omega^z}$. Hence
\[
 [g_z-a_z y']_{C^{1,\beta}(\partial\Omega^z\cap B_2)}+K_{\Omega^z}
 \leq s_0^\beta L^{-1}[g]_{C^{1,\beta}(\Gamma_{2s_0}(z))}
       +C(1+|a_z|)K_{\Omega^z}
 \leq C s_0^\beta(1+K_\Omega)\leq1
\]
if $s_0$ is small enough, since $|a_z|\leq M/L$.
Let $S_z$ be the matrix given by Proposition~\ref{reg:boundary-decay}
applied to $v_z$. Setting $P_z=LS_zR_z^{\mathsf T}$, we obtain
from \eqref{reg:boundary-average}
\[
 \fint_{\Omega_r(z)}|Du-P_z|^2\le CL^2(r/s_0)^{2\alpha}
 \qquad(0<r\le s_0),
\]
which implies \eqref{reg:all-centers}.

We adapt the patching argument in
\cite[Section~1.7, Theorem~1.28]{WangRegularity} to $L^2$ averages. Let $x\in\Omega_1$, $d=\operatorname{dist}(x,\partial\Omega)$
and $0<r<s_0/128$. If $d<s_0/32$, take a nearest boundary point $z$.
For $d\le4r$, the inclusion $\Omega_r(x)\subset\Omega_{5r}(z)$ and
\eqref{reg:all-centers} give
$r^{-n}\int_{\Omega_r(x)}|Du-P_z|^2\le CM^2r^{2\alpha}$.
For $4r<d<s_0/32$, apply \eqref{interior-estimate} with $P=P_z$ on
$B_{d/2}(x)\subset\Omega_{2d}(z)$ and use \eqref{reg:all-centers} to obtain
\[
 \operatorname*{osc}_{B_r(x)}Du
 \le C(r/d)^\sigma
 \left(\fint_{\Omega_{2d}(z)}|Du-P_z|^2\right)^{1/2}
 \le CM(r/d)^\sigma d^\alpha\le CM r^\alpha .
\]
For $d\ge s_0/32$, the same oscillation bound follows from
\eqref{interior-input} on $B_{s_0/64}(x)$, using
Corollary~\ref{en:caccioppoli} on $B_{s_0/32}(x)$ for the bound in terms of
$\|u\|_{L^\infty(\Omega_2)}$.
Since $|\Omega_r(x)|\ge cr^n$ by \eqref{geometry}, the local Campanato
criterion and the uniform gradient bound yield \eqref{main-estimate}.
\end{proof}

\section*{Declaration on the use of AI}

We used OpenAI's GPT-6 Astra to help polish and revise the exposition, particularly
the Introduction, and to typeset some of the longer
mathematical formulas in \LaTeX.
We also used it to search the literature for results that might imply
our conclusions or simplify our proofs. We originally proved the
weighted Hessian estimate in Section~\ref{pre:hessian} using spherical
harmonics. The search led us to Koshelev's inequality
\cite[Lemma~2.5]{Koshelev1995}, from which we obtain the estimate
by letting $\gamma\downarrow0$ and using odd reflection.

\end{document}